\documentclass[12pt,a4paper]{amsart}
\usepackage[utf8]{inputenc}
\usepackage[english]{babel}

\usepackage{amscd,amssymb}
\usepackage{amsmath}
\usepackage{amsthm}
\usepackage{graphicx}
\usepackage{fancybox}
\usepackage{epic,eepic}
\usepackage{amstext}
\usepackage{mathtools}
\usepackage{bm}
\usepackage{esint}
\usepackage{booktabs}
\usepackage[hide links]{hyperref}
\usepackage{comment}
\usepackage{mathtools}
\usepackage{tikz,pgfplots}
\usetikzlibrary{automata, positioning, arrows, decorations.pathreplacing, calc, chains, shapes.misc}
\usepackage[subrefformat=parens,labelformat=parens]{subcaption}
\usepackage{xfrac}
\usepackage{xcolor}
\usepackage[backend=bibtex, style=alphabetic]{biblatex}
\usepackage[noabbrev, capitalise, nameinlink]{cleveref}
\crefname{equation}{}{}
\crefname{assumption}{Assumption}{Assumptions}
\crefformat{equation}{\textup{#2(#1)#3}}

\makeatletter
\g@addto@macro\@floatboxreset\centering
\makeatother

\crefname{appendix}{Appendix}{Appendices}
\newtheorem{theorem}{Theorem}[section]
\newtheorem{lemma}{Lemma}[section]

\theoremstyle{definition}

\newtheorem{assumption}{}

\theoremstyle{remark}

\numberwithin{theorem}{section}
\numberwithin{equation}{section}
\numberwithin{figure}{section}

\def\with{\,:\,}

\DeclareMathOperator{\interior}{int} 
\renewcommand{\d}{\mathrm{d}}

\newcommand{\PP}{\mathcal{P}}
\newcommand{\ddt}{\bar \partial_t}

\usepackage[mathscr]{euscript}
\DeclareSymbolFont{rsfs}{U}{rsfs}{m}{n}
\DeclareSymbolFontAlphabet{\mathscrsfs}{rsfs}

\newcommand{\R}{\mathbb{R}}								
\newcommand{\I}{\mathcal{I}}
\newcommand{\K}{\mathcal{K}}
\newcommand{\RR}{\mathcal{R}}							
\newcommand{\E}{E}
\DeclareMathOperator{\supp}{supp}							
\newcommand{\scalar}[2]{( #1, #2 )} 			
\newcommand{\Tau}{\mathcal{T}}

\numberwithin{equation}{section}
\numberwithin{theorem}{section}

\AtBeginDocument{%
	\def\MR#1{}
}

\title[An LOD Method for Parabolic Mixed-Dimensional Problems]{A Localized Orthogonal Decomposition Method for Parabolic Mixed-Dimensional Problems}
\author[A.~Målqvist, M.~Mosquera, A.~Persson]{Axel Målqvist$^*$, Malin Mosquera$^*$, Anna~Persson$^\dag$}
\thanks{${}^*$ Department of Mathematical Sciences, Chalmers University of Technology and University of Gothenburg, SE-412 96 Gothenburg, Sweden, (\upshape{\{axel,malinni\}@chalmers.se})}
\thanks{${}^\dag$ Uppsala University, Department of Information Technology, Division of Scientific Computing, Sweden, (\upshape{apersson@it.uu.se})}

\begin{document}
	
	\begin{abstract}
	We consider a mixed-dimensional parabolic equation with rapidly varying coefficients and study its well-posedness. We further present a backward Euler multiscale method based on the localized orthogonal decomposition (LOD) method, which constructs locally supported basis functions that carry the fine-scale information of the problem into a coarse-scale approximation space. For this method, we derive error estimates and perform numerical experiments where we obtain an optimal convergence rate with respect to the coarse mesh size as well as  the localization size.
	\end{abstract}
	
	

\maketitle

\section{Introduction}

In this paper, we develop a numerical multiscale method to solve parabolic problems with rapidly varying coefficients, posed on mixed-dimensional domains. Such equations may for example appear when modeling heat transfer in heterogeneous media with thin immersed structures, e.g., cracks, reinforcements or fractures in the ground.

Solving models of materials with thin immersed structures becomes computationally demanding since the thin structures need to be resolved by a very fine grid. One way to tackle this is to instead model them as lower-dimensional interfaces, resulting in a mixed-dimensional model.

A motivational step leading up to mixed-dimensional models is the study of PDEs on surfaces, e.g., for the Laplace--Beltrami equation in \cite{Dziuk1988}. Trace-based methods, where the solution is viewed as the trace of a function in higher dimensions, have been studied in \cite{BuHaLaLaMa18, BuClHaLaMa14, OlReGr09}. See also the review articles regarding PDEs on surfaces can be found in \cite{Dziuk2013,BoDeoNo20}.

Mixed-dimensional problems, where thin structures are modeled as lower-dimensional interfaces, have been solved using the finite element method in e.g., \cite{Elliott2012,Martin2005,Boon2018}, and have further been tackled with e.g., multigrid methods in \cite{Arrars2019}, XFEM in \cite{DelPra2017} and virtual element methods in \cite{Fumagalli2018}. In \cite{HeMaMo23}, the authors used a fitted finite element method to solve the problem posed on a domain with arbitrarily many interfaces.

Parabolic equations arise for example when modeling heat transfer or groundwater flow. Numerical methods for solving parabolic equations posed on different types of domains have been studied in e.g., \cite{OlReXu14,Grande14}, where the problem is posed on surfaces, and in \cite{HaLaZa26}, where it is posed on a coupled bulk-interface domain with a moving interface. The need for multiscale methods increases when dealing with problems with rapidly varying coefficients. Multiscale methods have been studied in e.g., \cite{EEn03,BabO83,BabL11,OwZh08_2}.

We will turn our attention towards the Localized Orthogonal Decomposition (LOD) method, based on the ideas presented in \cite{MalP14, HenP13}, and more elaborately explained in \cite{MaPe20}. The LOD method uses approximation spaces that carry the fine-scale information, and therefore converges without pre-asymptotic effects. Because of the exponential decay of its basis functions, localization is possible, making the resulting numerical system reasonably sized.

A first step towards applying the LOD method to the mixed-dimensional model was taken in \cite{HeMaWa21}, and further developed in the elliptic setting in \cite{HaMaMo25}. The LOD method has been used in combination with parabolic equations in e.g., \cite{MaPe18}, and in \cite{LjMaMa22} the authors developed a multiscale technique to tackle coefficients that are rapidly varying in both space and time. In \cite{AlVe2021}, a multiscale method was used for the parabolic equation with one interface.

Here, we propose a backward Euler LOD method and show optimal convergence with respect to the quantities of interest that we want to preserve. The localization procedure that we use is based on the refined procedure from \cite{Dong2023,HLM25}. The resulting method computes the basis for the multiscale method once in the beginning and reuses the basis in every consecutive time step, resulting in a computationally feasible method. We further implement this method numerically and show that the obtained convergence is indeed as predicted.

The outline of the article is as follows. In \cref{sec:modelproblem}, we present the geometry, formulate the problem and show that a weak solution exists. In \cref{section:spatial_fem}, we present a backward Euler finite element method and show some auxiliary error estimates, stability and regularity results. In \cref{sec:BWE_LOD}, we introduce our multiscale space and state the backward Euler localized multiscale method, for which we derive the theoretical results regarding the error in \cref{sec:stability_error}. We complement this with numerical experiments that confirm our theoretical findings in \cref{sec:numerics}.

\section{Mixed-dimensional model problem}\label{sec:modelproblem}

In this section, we present the mixed-dimensional problem that will be examined throughout this paper. In \cref{subsec:geometry}, the underlying geometry is outlined, based upon the one introduced in \cite{HeMaMo23}. In \cref{subsection:function_spaces}, the function spaces that we will need are defined, and the final problem is then formulated in \cref{subsection:problem_formulation}, followed by an existence and uniqueness result stated and proved in \cref{subsection:existence_weak_sol}.

\subsection{Geometry}\label{subsec:geometry}

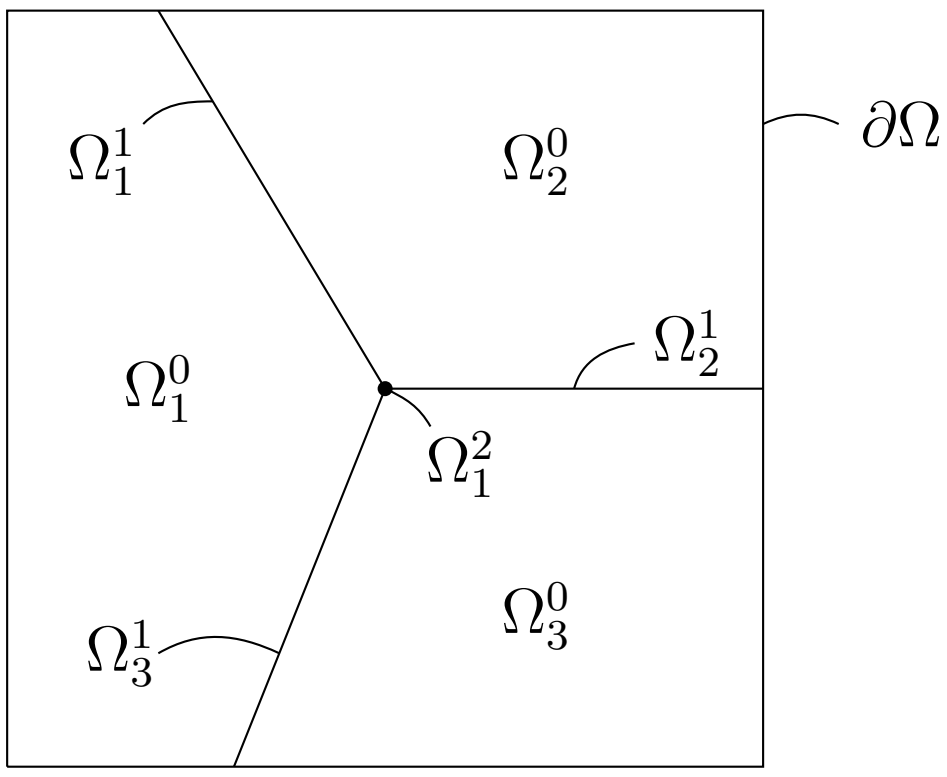
\begin{figure}[h!]
	\centering
	\begin{tikzpicture}[scale=5]
		\draw (0,0) -- (0,1) -- (1,1) -- (1,0) -- (0,0); 
		\draw (.3,0) -- (.5,.5) -- (.2,1); \draw (1,.5) -- (.5,.5); 
		\node at (.2,.5) {$\Omega_1^0$};
		\node at (.7,.8) {$\Omega_2^0$};
		\node at (.7,.2) {$\Omega_3^0$};
		\draw [-] (1,.85) to [out=25,in=155] (1.1,.85); \node [right] at (1.1,.85) {$\partial \Omega$};
		\node [circle, fill, black, inner sep=1pt] at (.5,.5) {};
		\draw [-] (.18,.85) to [out=45,in=180] (.272,.88); \node [right] at (.05,.8) {$\Omega^1_1$};
		\draw [-] (.75,.5) to [out=75,in=190] (.83,.56); \node [] at (.9,.56) {$\Omega^1_2$};
		\draw [-] (.2,.15) to [out=30,in=155] (.36,.15); \node [] at (.15,.15) {$\Omega^1_3$};
		\draw [-] (.5,.5) to [out=-25,in=120] (.56,.45); \node [] at (.6,.4) {$\Omega^2_1$};
	\end{tikzpicture}
	\caption{An example of a possible two-dimensional domain with interfaces.}\label{fig:domain_rules}
\end{figure}

To construct a mixed-dimensional geometry, we follow the approach introduced in \cite{HeMaMo23}. We consider an open, connected domain $\Omega \subset \R^d$, $d \in \{2,3\}$, with Lipschitz boundary. The domain $\Omega$ can be divided into subdomains $\Omega^c$, with $c$ denoting the codimension of the current subdomain. We will be interested in subdomains of codimension 0, 1, and 2 and can thus write the domain $\Omega$ as the union of the subdomains of these codimensions:
\begin{equation}
	\Omega = \Omega^0 \cup \Omega^1 \cup \Omega^2.
\end{equation}
These subdomains are in turn split into finitely many subdomain segments, $\Omega^c_i$, $i \in I^c$, where $I^c$ is an index set for the different segments. Each segment is contained within its corresponding planar hypersurface. We thus have
\begin{equation}
	\Omega^c = \bigcup_{i \in I^c} \Omega^c_i.
\end{equation}
The subdomain segments $\Omega^c_i$ are open in their natural topology. The closure denoted by $\overline\omega$ for a set $\omega$, is to be understood as the closure in $\R^d$.
A subdomain segment of higher codimensionality cannot be in the interior of a segment of lower codimensionality. In other words, either
\begin{align*}
	\Omega^{c+1}_j \subseteq \partial \Omega^c_i, \qquad \text{ or }  \qquad \Omega^{c+1}_j \cap \overline{\Omega^c_i} = \emptyset,
\end{align*}
for $i \in I^c$ and $j \in I^{c+1}$. This motivates the introduction of an adjacency relation $E^c$, which we define by
\begin{equation*}
	(i, j) \in E^c \quad \text{if} \quad \Omega^{c+1}_j \subseteq \partial \Omega^c_i,
\end{equation*}
i.e., two subdomain segments are neighbors if one of them constitutes part of the boundary of the other.
We further require that the segments $\Omega^c_i$ have Lipschitz boundaries, and that they are either points, lines, polygons or polyhedra, depending on their dimension.
An example of a domain that fulfills our description is shown in \cref{fig:domain_rules}.

\subsection{Function spaces}\label{subsection:function_spaces}

In order to formulate our parabolic problem posed on a geometry as described in \cref{subsec:geometry}, we need to introduce some notion of function spaces. We are interested in the $H^1$- and $L^2$-spaces together with the dual space $H^{-1}$, but since the domain is split into several parts of different codimensions, we must introduce these spaces posed on the different subdomains.

Starting with the $L^2$-functions, we will frequently shorten the notation for the $L^2$-scalar product $(\cdot,\cdot)_{L^2(\omega)}$ to simply $(\cdot,\cdot)_{\omega}$. We define the space
\begin{equation*}
	H(\Omega) \coloneqq \prod_{i \in I^0} L^{2}(\Omega^0_i) \times  \prod_{j \in I^1} L^{2}(\Omega^1_j),
\end{equation*}
with the
scalar product
\begin{equation*}
	(v,w)_H \coloneqq \sum_{i \in I^0} (v^0, w^0)_{\Omega^0_i} + \sum_{j \in I^1} (v^1,w^1)_{\Omega^1_j}
\end{equation*}
and its induced norm denoted $\|\cdot\|_H$.

Next, we define the space consisting of the $H^1$-functions on the different bulk subdomains as the product space of $H^1$-functions on all the bulk subdomains as
\[
V^0 \coloneqq \prod_{i \in I^0} H^1(\Omega_i^0),
\]
using the classical definition of product spaces. Next, we introduce an equivalent space for the interface subdomains, i.e., the subdomains of codimension $1$, with the added requirement that the functions are to be continuous across subdomains of codimension $2$. In other words, functions living on the interfaces are continuous between the different interfaces. This space is defined as
\[
V^1 \coloneqq \Big\{ v \in \prod_{j \in I^1} H^1(\Omega_j^1) \with v_j|_{\Omega_k^2} = v_{j'}|_{\Omega_k^2} \text{ for all } (j, k), (j', k) \in E^1 \Big\}.
\]
Now that we have defined these bulk and interface function spaces, we combine them into one space covering the whole geometry, by letting
\[
V \coloneqq V^0 \times V^1,
\]
and accordingly, we denote a function defined on this space $v = (v^0, v^1)$, where $v^0 \in V^0$ and $v^1 \in V^1$.
In order to also account for Dirichlet boundary conditions on $\partial \Omega$, we further introduce the spaces
\[
V^c_0 \coloneqq \{ v^c \in V^c \with v^c|_{\partial \Omega} = 0 \},
\]
for $c \in \{0,1\}$, and the corresponding full space
\[
V_0 \coloneqq V^0_0 \times V^1_0.
\]

The spaces $V$ and $V_0$ are equipped with the norm
\begin{equation}
	\label{eq:norm}
	\|v\|_V \coloneqq \left( \|v^0\|_{H^1(\Omega^0)}^2 + \|v^1\|_{H^1(\Omega^1)}^2 \right)^{1/2}.
\end{equation}

We let $V^{c,-1}(\Omega)$ denote the dual space to $V_0^c(\Omega)$ for $c \in \{0,1\}$, and $V^{-1}(\Omega)$ denote the dual space to $V_0(\Omega)$, with the pairing between $V^{-1}(\Omega)$ and $V_0(\Omega)$ given by
\[
\langle v^*, v \rangle_{V^{-1}(\Omega) , V_0(\Omega)} \coloneqq
\langle v^{0,*}, v^0 \rangle_{V^{0,-1}(\Omega) , V^0_0(\Omega)} + 
\langle v^{1,*}, v^1 \rangle_{V^{1,-1}(\Omega) , V^1_0(\Omega)},
\]
for $v^* = (v^{0,*}, v^{1,*}) \in V^{-1}(\Omega)$. We will also use the notation for Bochner spaces; $L^2(0,T\,; X)$, with $H^1(0,T \,; X)$ being understood as the space of functions $v$ with $v,\dot{v} \in L^2(0,T\,; X)$. Henceforth, we will frequently write $\lesssim$ when the inequality holds up to a constant.

\subsection{Problem formulation}\label{subsection:problem_formulation}

We are now ready to formulate the parabolic problem that we study in this paper. Consider the model problem
\begin{subequations}\label{eq:strong_form}
\begin{equation}
\begin{aligned}
	\dot u^0 - \nabla \! \cdot \! \left( A^0 \nabla u^0 \right) &= f^0, && \text{in } \Omega^0 \! \times \! (0,T], \\
	\dot u^1 - \nabla_\tau\!\cdot\!\left( A^1 \nabla_\tau u^1 \right) - \! \sum_{(i,j) \in E_0} B^1\!\left(u^0_i - u^1_j\right)
	&= f^1, && \text{in } \Omega^1 \! \times \! (0,T].
\end{aligned}
\end{equation}
We emphasize that this formulation merely serves as a model problem as the subdomains in our geometry are not smooth and hence the solution may not be $C^2$. This equation is coupled with some boundary and coupling conditions. First, we impose homogeneous Dirichlet conditions on the boundary $\partial \Omega$. At interface junctions, we enforce continuity of the solution and impose Kirchhoff's law, stating that the flux sums to zero. Lastly, the interface and bulk subdomains are coupled with a Robin coupling condition. This is written as
\begin{equation}
\begin{aligned}
	u^0 &= 0 && \text{on } \overline{\Omega^0} \cap \partial \Omega \times (0,T],\\
	u^1 &= 0 && \text{on } \overline{\Omega^1} \cap \partial \Omega \times (0,T],\\
	u^1_{j} &= u^1_{j'} && \text{on } \partial \Omega^1_j \cap \partial \Omega^1_{j'} \times (0,T],\\
	\sum_{(j, k) \in \E_1} n_{\Omega^1_{j}} \cdot A^1 \nabla_{\tau} u^1_{j} &= 0 && \text{on } \partial \Omega^1_{j} \cap \Omega^2_k \times (0,T],\\
	n_{\Omega^0_i} \cdot \left( A^0 \nabla u^0_i \right) + B^1 u^0_i 
	&= B^1 u^1_j, 
	&& \text{on } \partial \Omega^0_i \cap \Omega^1_j \times (0,T].
\end{aligned}
\end{equation}
We further impose initial conditions
\begin{equation}
\begin{aligned}
	u^0(0,x) &= u^0_0(x), \qquad u^1(0,x) = u^1_0(x),
\end{aligned}
\end{equation}
\end{subequations}
for $x \in \Omega^0$ and $x \in \Omega^1$ respectively.

Before presenting the corresponding weak form, we make the following assumptions on the coefficients:
\begin{assumption}\label{ass:A}
	$A^c \in L^\infty(\Omega^c)$ for $c \in \{0,1\}$ and is bounded from above and below a.e. in $\Omega^c$, by
	\begin{equation*}
		0 < \underline{\alpha} \leq A^c(x) \leq \overline{\alpha} < \infty,
	\end{equation*}
\end{assumption}
\begin{assumption}\label{ass:B}
	$B^1 \in L^\infty(\Omega^1)$ and is bounded from above and below a.e. in $\Omega^1$ by 
	\begin{equation*}
		0 < \underline{\beta} \leq B^1(x) \leq \overline{\beta} < \infty,
	\end{equation*}
\end{assumption}
\begin{assumption}\label{ass:f}
	$f , \, \dot{f} \in L^2(0,T; H)$, where $f \coloneqq (f^0,f^1)$ and $\dot f \coloneqq (\dot f^0,\dot f^1)$, and
\end{assumption}
\begin{assumption}\label{ass:u0}
	$D^2 u^c_{0}\,|_{\Omega_i^c} \in L^2(\Omega^c_i)$ for all $c \in \{0,1\}$ and $i \in I^c$.
\end{assumption}

We now formulate the weak form of problem \eqref{eq:strong_form}: find $u \in L^2(0, T; V_0(\Omega))$, with $\dot{u} \in L^2(0, T; V^{-1}(\Omega))$, such that $u^0(0,x) = u^0_0(x)$, $u^1(0,x) = u^1_0(x)$ and 
\begin{subequations}\label{eq:weak_form}
\begin{align}
	m( \dot{u}, v) +
	a(u,v) = F(v), \qquad \text{ for all } v \in V_0(\Omega),
\end{align}
where the linear and bilinear forms are defined through
\begin{equation}
\begin{aligned}
	m(v,w) &\coloneqq
	\langle v^0,w^0 \rangle_{V^{0,-1}(\Omega^0) , V^0_0(\Omega^0)} + \langle v^1,w^1 \rangle_{V^{1,-1}(\Omega^1) , V^1_0(\Omega^1)}
	, \\
	a(v,w) &\coloneqq (A^0 \nabla v^0, \nabla w^0)_{\Omega^0}
	+ (A^1 \nabla_\tau v^1, \nabla_\tau w^1)_{\Omega^1} \\
	&+ \sum_{(i,j) \in \E_0} \! (B^1(v^0_i - v^1_j), w^0_i - w^1_j)_{\Omega^1_j},\\
	F(v) &\coloneqq (f^0, v^0)_{\Omega^0} + (f^1, v^1)_{\Omega^1}.
\end{aligned}
\end{equation}
\end{subequations}
Contrary to the strong formulation \eqref{eq:strong_form}, this problem is well-posed for the geometry that we are concerned with, which is shown in \cref{subsection:existence_weak_sol}.
Subsequently, we will frequently make use of the energy norm defined by $\|v\|_a \coloneqq \sqrt{a(v,v)}$, which is equivalent to the norm $\|\cdot\|_V$ in accordance with the next lemma.

\begin{lemma}[Coercivity and boundedness]
\label{lemma:boundedness_coercivity}
The bilinear form $a$ is coercive and bounded on $V_0$, i.e.,\ there is a constant $C > 0$, that solely depends on the geometry of $\Omega$, such that
\begin{equation*}
\begin{aligned}
	a(v, v) &\ge C (\underline \alpha^{-1} + \underline \beta^{-1})^{-1} \|v\|_V^2 &&\text{ for all } v \in V_0, \\
	a(v, w) &\le C (\overline{\alpha} + \overline{\beta}) \| v \|_V \, \| w\|_V  &&\text{ for all } v \in V_0 \text{, } w \in V_0.
\end{aligned}
\end{equation*}
\end{lemma}

\begin{proof}
For a proof, we refer to \cite[Lemma 1, 2]{HeMaMo23}.
\end{proof}

\subsection{Existence of weak solutions}\label{subsection:existence_weak_sol}

Given the weak formulation \cref{eq:weak_form} posed on the type of geometry described in \cref{subsec:geometry}, one must show that a weak solution to such a problem exists. This we do in accordance with Galerkin's method as presented in \cite{Evans10}, meaning that we first construct finite-dimensional approximations of a solution and then pass to limits to show that it exists. For this purpose, we let $w_k(x)$ be smooth functions such that $\{w_k\}^\infty_{k = 0}$ constitutes an orthogonal basis for $V_0$ with respect to the bilinear form, and an orthonormal one for $H$. Such a basis exists by the spectral theorem since $V_0 \hookrightarrow H$ compactly. For a proof of the latter, see \cref{app:cont_embedding}.

We now consider a function of the form
\begin{equation}
	u_m = \sum_{k = 0}^m d_{k,m} (t) w_k,
	\label{eq:u_m_def}
\end{equation}
where for $k = 0,\ldots,m$ and $t \in [0,T]$, $d_{k,m} (t)$ should satisfy
\begin{subequations}
\begin{align}
	d_{k,m}(0) &= (u_0,w_k), \quad \text{and} \label{eq:approx_constraints_initial} \\
	m(\dot u_m, w_k) + a(u_m, w_k) &= F(w_k). \label{eq:approx_constraints_weakform}
\end{align}\label{eq:approx_constraints}
\end{subequations}
\begin{lemma}
There exists a function $u_m$ of the form \cref{eq:u_m_def} such that \cref{eq:approx_constraints} is fulfilled.
\end{lemma}
\begin{proof}
Since $\{w_k\}_{k=0}^\infty$ constitutes an orthonormal basis of $H$, \eqref{eq:approx_constraints_weakform} can be written as
\begin{equation*}
	\dot{\bm{d}}_m(t) + \hat{A}\bm{d}_m(t) = \bm{b},
\end{equation*}
for $\bm{d}_m \coloneqq (d_{k,m})_{k = 0}^m$, $\hat A \coloneqq (a(w_k,w_i))^m_{k,i = 0}$ and $\bm b \coloneqq F(w_k)_{k = 0}^m$. Since this is a linear ODE, a unique solution $\bm{d}_m(t)$ exists for a.e. $t \in [0,T]$ and $u_m$ defined by equation \eqref{eq:u_m_def} thus exists and fulfills equation \eqref{eq:approx_constraints}.
\end{proof}

\begin{theorem}[Energy estimates]\label{thm:u_m_energy}
	Under \cref{ass:A,ass:B,ass:f}, it holds that
	\begin{equation}
	\begin{aligned}
		\max_t \|u_m(t)\|_{H} + \|u_m\|_{L^2(0,T\,;V)} + \|\dot u_m\|_{L^2(0,T\,;V^{-1})} & \\
		\leq C (\|u_0\|_{H} + \|f\|_{L^2(0,T\,;H)}).
	\end{aligned}
	\end{equation}
\end{theorem}

\begin{proof}
The proof from \cite{Evans10} carries over using the $V$- and $H$-norms in place of the $H^1_0$- and $L^2$-norms, the coercivity and boundedness results from \cref{lemma:boundedness_coercivity} and the fact that $m(\dot u_m, u_m) = \frac{\d}{\d t}(\frac{1}{2} \|u_m\|^2_{H})$, which is easily seen from the definition of $m(\cdot,\cdot)$.
\end{proof}

We are now ready to state an existence and uniqueness result.

\begin{theorem}[Existence and uniqueness]\label{thm:existence_uniqueness}
Under the \cref{ass:A,ass:B,ass:f}, there exists a unique solution to the weak formulation \cref{eq:weak_form}.
\end{theorem}
\begin{proof}
The proofs of Theorems 3 and 4 from \cite[Chapter 7.1]{Evans10} carry over to our setting using our function spaces $V$, $H$ and $V^{-1}$ in place of $H^1_0$, $L^2$ and $H^{-1}$. Their proof uses the Lions--Magenes Lemma, which presumes that the spaces constitute a Gelfand triple. For a proof that this is still true in our setting, see \cref{app:cont_embedding}.
\end{proof}

\section{Finite element theory}\label{section:spatial_fem}\mbox{}

In this section, we present a backward Euler fitted finite element method as an intermediate, auxiliary step towards introducing the backward Euler multiscale method that will be presented in \cref{sec:BWE_LOD}. The error estimates in this section will be convenient for the proofs that arise later in the multiscale sections.

\subsection{Fitted discretisation}\label{subsection:fitted_discretisaton_fine_scale}
First, let $\Tau^0_h$ and $\Tau^1_h$ be quasi-uniform, shape-regular partitions of $\overline{\Omega^0}$ and $\overline{\Omega^1}$ respectively, containing closed simplices that are of diameter $\leq h$ for some $h > 0$. The simplices in $\Tau^1_h$ should constitute the sides of some simplices in $\Tau^0_h$, i.e., for some $T^0 \in \Tau^0_h$ and $T^1 \in \Tau^1_h$, either $T^1 \cap T^0 = \emptyset$, $T^1 \cap T^0 = T^1$ or $T^1 \cap T^0 \in \partial T^1$.

Further, we introduce the discretised function spaces
\begin{equation*}
	\begin{aligned}
		&V^1_h \coloneqq \{ v^1 \in C(\overline{\Omega^1}) \with v^1 \in \mathcal P^1(\Tau^1_h), v^1|_{\partial \Omega} = 0 \} \\
		&V^0_h \coloneqq \prod_{i \in I^0} \{ v^0 \in C(\overline{\Omega_i^0}) \with v^0 \in \mathcal P^1(\Tau^0_h), v^0|_{\partial \Omega} = 0 \},
	\end{aligned}
\end{equation*}
where $\mathcal P^1(\Tau^c_h)$ denotes the space of piecewise linear functions on the triangulation $\Tau^c_h$. We let $\{\varphi^c_z\}_z$ denote the usual nodal basis functions of $V^c_h$ corresponding to the nodes $z$ in $\Tau^c_h$, for $c \in \{0,1\}$. Together, these define the final discretisation space $V_h \coloneqq V^0_h \times V^1_h$.

\subsection{Backward Euler FEM scheme}\label{subsection:bw_euler_fem}
In order to define the backward Euler FEM scheme, we first introduce a discretisation of the time variable by letting $0 = t_0 < t_1 < \dots < t_N = T$ with the uniform time step $t_n - t_{n-1} = \tau$.
Equipped with the discretisation spaces, we are now ready to formulate the backward Euler fitted finite element method: for $n = 1, \ldots, N$, find $\bold{u_h} \coloneqq \{u_{n,h}\}_{n=0}^N$ with $u_{n,h} \in V_h$ such that
\begin{equation}\label{eq:fully_discrete_FEM_scheme}
	m(\ddt u_{n,h}, v_h) + a(u_{n,h}, v_h) = (f(t_n), v_h) \qquad \text{ for all } v_h \in V_h
\end{equation}
and $u_{0,h} = \mathcal R_h u_0$, where $\RR_h$ denotes the elliptic projection, i.e., for $v \in V$, $a(\RR_h v, w) = a(v, w)$ for all $w \in V_h$, and the discrete time derivative $\ddt$ is defined through
\begin{equation*}
	\ddt v_n \coloneqq \frac{v_{n} - v_{n-1}}{\tau}.
\end{equation*}

Backward Euler is unconditionally stable, which holds for this type of problem as well, as we prove in the next lemma. This is needed in order to prove an error estimate for the fully discrete problem.

\begin{lemma}[Stability]\label{lemma:stability_fem}
Let $\bold{u_h} \coloneqq \{u_{n,h}\}_{n=0}^N$ be the solution to \cref{eq:fully_discrete_FEM_scheme}. Then it holds that
\begin{equation}\label{eq:stability_fem}
	\sum_{j=1}^n\tau \| \ddt u_{j,h} \|^2_H + \| u_{n,h} \|^2_V \, 
	\lesssim \,
	\| u_{0,h} \|^2_V \, + \, \tau \sum^n_{j = 1} \| f_j \|^2_{H},
\end{equation}
where the constant depends on $\underline \alpha$, $\overline{\alpha}$, $\underline \beta$ and $\overline{\beta}$.
\end{lemma}

\begin{proof} 
Let $\tau \ddt u_{n,h}$ be a test function in \eqref{eq:fully_discrete_FEM_scheme}. Using Young's inequality and multiplying by $2$, we then get
\begin{equation*}
	\tau \| \ddt u_{n,h} \|^2_H + 2 a(u_{n,h}, \, u_{n,h} - u_{n-1,h}) \leq \tau \| f_n \|^2_H.
\end{equation*}
Noting that $\|u_{n,h}\|^2_a - \| u_{n-1,h} \|^2_ a + \|u_{n,h} - u_{n-1,h} \|^2_a = 2a(u_{n,h}, u_{n,h} - u_{n-1,h})$, we obtain
\begin{equation*}
	\tau \| \ddt u_{n,h} \|^2_H - \| u_{n-1,h}\|^2_a + \|u_{n,h} \|^2_a + \|u_{n,h} - u_{n-1,h} \|^2_a \leq \tau \| f_n \|^2_H, 
\end{equation*}
which, after summing over $n$ and disregarding one of the non-negative terms, gives us
\begin{equation*}
	\sum_{j = 1}^n \tau \| \ddt u_{j,h} \|^2_H + \| u_{n,h} \|^2_a \leq \| u_{0,h}\|^2_a + \sum_{j = 1}^n \tau \| f_j \|^2_H.
\end{equation*}
Lastly, using the coercivity and boundedness estimates from \cref{lemma:boundedness_coercivity}, we arrive at \eqref{eq:stability_fem}.
\end{proof}
With this stability estimate, we can formulate and prove the following fully discrete a priori estimate.
\begin{theorem}[Fully discrete error estimate]
	Let $u_{n,h}$ and $u$ be the solutions to \cref{eq:fully_discrete_FEM_scheme} and \cref{eq:weak_form} respectively. Assume $D^2 u, D^2 u_0 \in H$, $D^2 \dot u \in L^1(0,T; H)$ and $\ddot u \in L^1(0,T; H)$. Then it holds that
	\begin{equation*}
	\begin{aligned}
		\| u(t_n) - u_{n,h} \|_V^2
		&\leq C \, h^2
		\left(
		\| D^2 u_0\|^2_H + \int_{0}^{t_n} \| D^2 \dot u \|^2_H \, \d s \right)\\
		&+ C\, \tau^2 \int_{0}^{t_n} \| \ddot u \|^2_H \, \d s,
	\end{aligned}
	\end{equation*}
where $C = C(\underline\alpha, \underline\beta, \overline\alpha, \overline\beta)$.
\end{theorem}

\begin{proof} The proof follows a standard procedure, where the error is first decomposed into a $\theta_n$ part and a $\rho_n$ part. The $\rho_n$ term is directly bounded using the elliptic error estimate from \cite[Theorem 2]{HeMaMo23}. The $\theta_n$ term is treated by formulating a new weak form, to which we then apply the stability estimate from \cref{lemma:stability_fem}. This results in three different parts to bound, as per the usual procedure, which are then treated using Jensen's inequality, Taylor's formula and the elliptic error estimate referred to above. The result then follows.
\end{proof}

We need the following regularity of the discrete finite element approximation for analysis later on.
\begin{lemma}\label{lemma:FEM_regularity}
Let $\bold{u_h}$ be the solution to \eqref{eq:fully_discrete_FEM_scheme}. If $u_{0,h}=0$ we have the bound
\begin{align}
\|\ddt u_{n,h}\|^2_{H} + \sum_{j=1}^n \tau \|\ddt u_{j,h}\|^2_V &\leq C\bigg(\|f_1\|^2_H +  \sum_{j=1}^n \tau\|\ddt f_j\|^2_H\bigg)\label{eq:FEM_regularity_1}
\end{align}
and if, in addition, $f_1 \in V_0$, 
\begin{subequations}
\begin{align}
\sum_{j=2}^n \tau \|\ddt^2 u_{j,h}\|^2_{H} +\|\ddt u_{n,h}\|^2_V &\leq C\bigg(\|f_1\|^2_V +  \sum_{j=2}^n \tau\|\ddt f_j\|^2_H\bigg) \label{eq:FEM_regularity_1_alt} \\
\|\ddt u_{1,h}-\Pi_hf_1\|_H&\le C\tau^{1/2}\|f_1\|_V \label{eq:FEM_regularity_1_alt2}
\end{align}    
\end{subequations}
where $\Pi_h$ denotes the $L_2$-projection onto $V_h$.
If $f=0$,
\begin{subequations}\label{eq:FEM_regularity_2}
\begin{align}
\|\ddt u_{n,h}\|_{H} &\lesssim t_n^{-1/2}\|u_{0,h}\|_{V} \label{eq:FEM_regularity_2_a}\\
\|\ddt u_{n,h}\|_{V} &\lesssim t_n^{-1}\|u_{0,h}\|_{V}\label{eq:FEM_regularity_2_b} \\
\|\ddt^2 u_{n,h}\|_H &\lesssim t_n^{-3/2} \|u_{0,h}\|_V, \quad n\geq 2 \label{eq:FEM_regularity_2_c}
\end{align}
\end{subequations}
\end{lemma}

\begin{proof}
We prove \eqref{eq:FEM_regularity_1_alt} here and note that the bounds in \eqref{eq:FEM_regularity_1} and \eqref{eq:FEM_regularity_2_a}-\eqref{eq:FEM_regularity_2_b} follow from the argument for the classical parabolic problem on a single domain, see \cite[Theorem 9.1]{MaPe20} and \cite{MaPe18}. The proof there uses only that $m(\cdot,\cdot)$ is an inner product on the finite-dimensional space $V_h$, and that $a(\cdot,\cdot)$ is symmetric, bounded and coercive, all of which hold in the mixed-dimensional setting as well. The bound in \eqref{eq:FEM_regularity_2_c} corresponds to \cite[Theorem~3.1]{MaPe18} but with initial data in $V$. The proof follows by considering the initial data $\|\mathcal A_h^{1/2} u_{0,h}\|_H = \|u_{0,h}\|_a$ and applying \cite[Lemma~7.3]{Thomee2006} with $j=3/2$ and $n\geq 2$, where $\mathcal A_h$ is the operator $\mathcal A_h: V_h \to V_h$ such that
\begin{align*}
    m(\mathcal A_h v, w_h) = a(v,w_h), \quad \forall w_h \in V_h.
\end{align*}

The bound in \eqref{eq:FEM_regularity_1_alt} is slightly sharper than \eqref{eq:FEM_regularity_1} and is used to prove higher order convergence for the LOD method when $f$ admits higher regularity.

Assume $u_{0,h}=0$. From \eqref{eq:fully_discrete_FEM_scheme} it follows, by applying the discrete time derivative, that 
\begin{align}\label{eq:ddt_stability}
m(\ddt^2 u_{n,h}, v_h) + a(\ddt u_{n,h}, v_h) = (\ddt f_n,v_h) \quad \forall v_h \in V_h, \ n \geq 2.
\end{align}
Choosing $v_h = \ddt^2 u_{n,h}$ and following an argument similar to the stability proof in Lemma~\ref{lemma:stability_fem}, we deduce
\begin{align*}
\sum_{j=2}^n \tau \|\ddt^2 u_{j,h}\|^2_H + \|\ddt u_{n,h}\|^2_{V} \leq C\bigg(\|\ddt u_{1,h}\|^2_V +  \sum_{j=2}^n \tau\|\ddt f_j\|^2_H\bigg), \quad n \geq 2.
\end{align*}
To bound $\|\ddt u_{1,h}\|_V$, we choose $v =  \Pi_h f_1 - \ddt u_{1,h} \in V_h$ in \eqref{eq:fully_discrete_FEM_scheme}. This gives
\begin{align*}
m(\ddt u_{1,h},\Pi_h f_1 - \ddt u_{1,h}) + a(u_{1,h},\Pi_h f_1 - \ddt u_{1,h}) = (f_1, \Pi_h f_1 - \ddt u_{1,h}).
\end{align*}
With this particular choice of test function, we may rewrite the first term on the left hand side as (recall that $u_{0,h} = 0$)
\begin{align*}
m(\ddt u_{1,h},\Pi_h f_1 - \ddt u_{1,h}) &= m(\Pi_h f_1 - \ddt u_{1,h},\ddt u_{1,h}) \\&= m(f_1 - \ddt u_{1,h},\ddt u_{1,h}) \\ &= a(u_{1,h}, \ddt u_{1,h}) = \tau\|\ddt u_{1,h}\|^2_a.
\end{align*}
Similarly, the second term can be rewritten as
\begin{align*}
a(u_{1,h},\Pi_h f_1 - \ddt u_{1,h}) &= m(\Pi_h f_1 -\ddt u_{1,h},\Pi_h f_1 - \ddt u_{1,h}) \\&= \|\Pi_h f_1 - \ddt u_{1,h}\|^2_{H},
\end{align*}
and the term on the right hand side
\begin{align*}
m(f_1,\Pi_h f_1 - \ddt u_{1,h}) &= m(\Pi_h f_1, \Pi_h f_1 - \ddt u_{1,h}) \\&= a(u_{1,h},\Pi_h f_1) \leq \|u_{1,h}\|_a\|\Pi_h f_1\|_a \\&= \tau \|\ddt u_{1,h}\|_a \|\Pi_h f_1\|_a.
\end{align*}
Combining this, we have
\begin{align*}
    \tau\|\ddt u_{1,h}\|^2_a + \|\Pi_h f_1 - \ddt u_{1,h}\|^2_{H} \leq \tau \|\ddt u_{1,h}\|_a \|\Pi_h f_1\|_a
\end{align*}
In particular, $\|\ddt u_{1,h}\|_V \lesssim \|\Pi_h f_1\|_V \lesssim \|f_1\|_V$, where we have used the stability of $\Pi_h$ in the $V$-norm, which holds on quasi-uniform meshes, and the fact that $f_1 \in V_0$.  Furthermore, we deduce $\|\Pi_hf_1 - \ddt u_{1,h}\|_H^2\le\tau\|\Pi_hf_1\|_a^2\lesssim\tau\|f_1\|_V^2$, which is \eqref{eq:FEM_regularity_1_alt2}. 
\end{proof}

\section{A backward Euler multiscale method}\label{sec:BWE_LOD}

In this section, we present a multiscale method for the mixed-dimensional parabolic equation based on combining the backward Euler method in time and the LOD method in space, as developed for the corresponding elliptic problem in \cite{HaMaMo25}. The multiscale method encodes problem-specific information into the approximation space and is thus able to approximate the solution of problems with rapidly varying coefficients without the pre-asymptotic effects one can see using the standard finite element method.

\subsection{Prototypical spatial discretisation}\label{subsection:prototypical_LOD}\mbox{}

We begin by describing the prototypical spatial multiscale method. This method is defined in relation to a coarse mesh that does not resolve the fine-scale variations of the problem. Hence we define meshes $\Tau^0_H$ and $\Tau^1_H$ with the same conditions as for the fine-scale meshes $\Tau^0_h$ and $\Tau^1_h$ as described in \cref{subsection:fitted_discretisaton_fine_scale}.
The coarse mesh simplices are of diameter $\leq H$ for some $H > h > 0$, and we assume that the meshes $\Tau^c_h$ and $\Tau^c_H$ are nested for $c \in \{0,1\}$.

The multiscale method is based on quantities of interest, QOI, whose information one wants to preserve. In this case, we want to encode information about the element-wise average on the coarse mesh. Thus, for each $T^c \in \Tau^c_H$, we define a corresponding quantity of interest, $q_{T^c}$ as per
\begin{equation*}
	q_{T^c} (v) \coloneqq \frac{1}{|T^c|_{d-c}} \int_{T^c} v^c \, \mathrm{d}x,
\end{equation*}
for $c \in \{0,1\}$. Here, $|T^c|_{d-c}$ denotes the volume of $T^c$ in $d-c$ dimensions. We may now define the fine-scale space $W$, which consists of functions that average out on a coarse scale.
\begin{equation*}
	W \coloneqq \{w \in V_0 \with q_{T^c}(w) = 0 \text{ for all } T^c \in \mathcal{T}^c_H, \, c \in \{0,1\} \}.
\end{equation*}

Using this fine-scale space, we can define our prototypical finite-dimensional approximation space $\tilde{V}_H$ as the $a$-orthogonal complement to $W$ in $V_0$, making sure that the problem-specific, fine-scale information is encoded into it:
\begin{equation*}
	\tilde{V}_H \coloneqq \{v \in V_0 \with a(v,w) = 0 \text{ for all } w \in W\}.
\end{equation*}
Defining an elliptic projection operator $\RR \colon V_0 \to \tilde V_H$ as the $a$-orthogonal projection given by
$$a(\RR v, w) = a(v, w)$$
 for all $w \in \tilde V_H$, we have that $\tilde V_H = \RR V_0$. It is possible to construct basis functions of the approximation space $\tilde V_H$, as shown in \cite{HaMaMo25}. They are globally supported and thus, computing them is resource-demanding. Hence, one wants to localize the basis functions. In order to obtain a non-deteriorating localization error, we follow the localization procedure proposed in \cite{Dong2023} and further developed in \cite{HLM25}, where the operator $\RR$ is decomposed into several components, some of which are subject to localization.

\subsection{Localization}\label{subsection:practical_ms_localisation}
In this subsection, we describe the localized multiscale method, starting by introducing the notion of patches, which will be utilised for the localization procedure. We let a patch of order $\ell$ around a bulk mesh element $T^0 \in \Tau^0_H$ be defined recursively by
\begin{subequations}
\begin{align}
	\mathsf{N}_\ell(T^0) &\coloneqq \mathsf{N}_{1} ( \mathsf{N}_{\ell - 1} (T^0)), \\
	\mathsf{N}_1 (T^0) &\coloneqq \bigcup \{S \in \Tau_H^c, \,c \in \{0,1\}  : \overline{S} \cap \overline{T^0} \neq \emptyset\}. \label{def:1st_order_patch}
\end{align}
\end{subequations}
Note that interface mesh elements are included in the patches according to this definition.
Based on these patches, we define localized spaces that our localized method will use:
\begin{equation*}
\begin{aligned}
	V^\ell_{T^0} &\coloneqq \{v \in V_0 : \supp (v) \subset \mathsf{N}_\ell(T^0) \}, \\
	M^\ell_{T^0} &\coloneqq \{\mu \in \R^N : \mu_{S^c} = 0 \text{ for all } S_c \not\subset \mathsf{N}_\ell(T^0), \, c \in \{0,1\} \}.
\end{aligned}
\end{equation*}

In order to define a localized elliptic projection operator, we first introduce a coarse grid interpolation operator $\I_H : V \to V_H$, where $V_H$ is the space of piecewise linear functions on the coarse grid $\Tau_H$ and $\I_H v = (\I^0_H v^0, \I^1_H v^1)$. This operator should fulfill the following approximation and stability estimates, with the fine-scale space $W$ forming its kernel:
\begin{align*}
	& &H^{-1} \|v^0 - \I^0_H v^0 \|_{L^2(T^0)} + \| \nabla \I^0_H v^0 \|_{L^2(T^0)} &\leq C \| \nabla v^0 \|_{L^2(\mathsf{N}_1^0(T^0))},\\
	& & H^{-1} \|v^1 - \I^1_H v^1 \|_{L^2(T^1)} + \| \nabla_\tau \I^1_H v^1 \|_{L^2(T^1)} &\leq C \| \nabla_\tau v^1 \|_{L^2(\mathsf{N}_1^1(T^1))},\\
	& & \I_H w &= 0 \quad \text{ for all } w \in W,
\end{align*}
where $\mathsf{N}^c_1 (T^c) \coloneqq \bigcup \{S^c \in \Tau^c_H : S^c \cap T^c \neq \emptyset, S^c \subset \Omega^c_i \}$ for $c \in \{0,1\}$ and $i$ such that $T^c \subset \Omega^c_i$, is the equivalent to definition \cref{def:1st_order_patch} but only taking into account one of the subdomain segments. The operator that is used in this paper fulfilling these requirements is $\I_H$, defined component-wise around an interior node $z^c$ of the mesh $\Tau^c_H$ by
\begin{equation*}	\I^c_H v (z^c) = 
	\begin{cases}
	\frac{1}{\# \Tau^c_H(z^c)}
	\sum_{T^c} q^c_{T^c}(v^c) \Lambda_{z^c}, &z^c \in \interior \Omega, \\
	0, &z^c \in \partial \Omega,
	\end{cases}
\end{equation*}
where $\Lambda_{z^c}$ denotes the conventional hat/tent function around the node $z^c$ and $\# \Tau^c_H(z^c)$ denotes the number of elements $T^c \in \Tau^c_H$ for which $z^c \in \overline{T^c}$.

Using this interpolation operator,
we can define a localized projection operator by
\begin{equation}
	\RR^\ell \coloneqq \I_H - \sum_{T^0 \in \Tau^0_H} \K^\ell_{T^0},
\end{equation}
where $\mathcal K_{T^0}^\ell$ are the localized operators fulfilling
\begin{subequations}
\label{eq:defKTloc} 
\begin{align}
	& a (\mathcal K_{T^0}^\ell v, w)& +&  &b(w,\lambda^\ell) & &=\quad  &a_{T^0}(\mathcal I_H v,w), && \label{eq:defKTloc1}\\
	& b(\mathcal K_{T^0}^\ell v,\mu)                   &   &         &    & &=\quad  &-b_{T^0}(v-\mathcal I_H v,\mu), &&\label{eq:defKTloc2}
\end{align}
\end{subequations}
for $(\K^\ell_{T^0}v, \lambda^\ell)\in V^\ell_{T^0} \times M^\ell_{T^0}$ and for all $(w, \mu) \in  V_{T^0}^\ell \times M_{T^0}^\ell$. Here, $b(v,\mu) \coloneqq \sum_{c \in \{0,1\}} \sum_{T^c \in \Tau^c_H} \mu_{T^c} q_{T^c}(v)$ for $v \in V$ and $\mu \in \R^N$ with $N$ being the total number of coarse mesh elements, and $a_{T^0}$ and $b_{T^0}$ denote restrictions of the bilinear forms $a$ and $b$ to the element $T^0 \in \Tau^0_H$ such that $\sum_{T^0} a_{T^0} = a$ and $\quad \sum_{T^0} b_{T^0} = b$. Letting $n(T^1) \coloneqq \#\{K^0 \in \Tau^0_H: T^1 \subset \partial K^0\}$ denote the number of coarse bulk mesh elements that have the interface mesh element $T^1$ as part of its boundary, we define $a_{T^0}$ and $b_{T^0}$ via
\begin{align}
\begin{split}\label{eq:defAT0}
	a_{T^0}(v, w) & \coloneqq  \scalar{A^0 \nabla v^0}{\nabla w^0}_{T^0} + \sum_{T^1 \subset \partial T^0} \frac{1}{n(T^1)} \scalar{A^1 \nabla_\tau v^1}{\nabla_\tau w^1}_{T^1} \\
	&\qquad+ \sum_{T^1 \subset \partial T^0} \scalar{B^1 (v^0|_{T^0} - v^1)}{w^0|_{T^0} - w^1}_{T^1},
\end{split}
\\
b_{T^0}(v,\mu) &\coloneqq \mu_{T^0}q_{T^0}(v) + \sum_{T^1 \subset \partial T^0} \frac{1}{n(T^1)}\mu_{T^1}q_{T^1}(v).
\end{align}

Equipped with the new operator $\RR^\ell$, we can finally arrive at a definition of our localized multiscale approximation space. We define
\begin{equation}
	\tilde V^\ell_H \coloneqq \RR^\ell V_0.
\end{equation}

Performing the localization this way, rather than merely localizing the operator $\RR$ directly, we obtain the following localization error, which does not deteriorate when refining the coarse mesh size $H$.

\begin{theorem}[Localization error]
For $v \in V_0$, it holds that
	\begin{equation}\label{eq:loc_err}
		\| (\mathcal R - \mathcal R^\ell) v \|_V \lesssim \ell^{(d-1)/2} e^{-c\ell} \|v\|_V,
	\end{equation}
where $c > 0$ is a constant independent of $H$ and $\ell$.
\end{theorem}
\begin{proof}
For a proof of this theorem, we refer the reader to \cite[Thm 5.2]{HaMaMo25}.
\end{proof}

\subsection{The practical backward Euler multiscale method}\label{subsection:practical_bw_euler}\mbox{}
In order to formulate the practical backward Euler multiscale method, we additionally introduce the elliptic projection operator $\PP^\ell_H \colon V_0 \to \tilde V^\ell_H$ through
\begin{equation}\label{P_proj_def}
	a(\PP^\ell_H v, \tilde v^\ell_H) = a(v, \tilde v^\ell_H)
\end{equation}
for all $\tilde v^\ell_H \in \tilde V^\ell_H$. Note that this operator does not coincide with the operator $\RR^\ell$.

Using the same time discretisation as in \cref{subsection:bw_euler_fem}, we then state the practical backward Euler multiscale method as finding $\bold{\tilde u^\ell_H} \coloneqq \{\tilde u^{\ell}_{n,H}\}_{n=0}^N$, where $\tilde{u}^{\ell}_{n,H} \in \tilde{V}^\ell_H$ such that
\begin{subequations}	\label{eq:prototypical_thetaLOD}
\begin{align}
	m\!\left(\ddt \tilde{u}^{\ell}_{n,H} ,\tilde{v}^\ell_H\right)
	+ a(\tilde{u}^{\ell}_{n,H}, \tilde{v}^\ell_H) &= (f_n,\tilde{v}^\ell_H)_{\Omega} \quad \text{and}
	\label{eq:prototypical_thetaLOD_weak} \\
	a(\tilde u^{\ell}_{0,H}, \tilde v^\ell_H) &= a(u_{0,h}, \tilde v^\ell_H) \label{eq:prototypical_thetaLOD_init}
\end{align}
\end{subequations}
for all $\tilde{v}^\ell_H \in \tilde{V}^\ell_H$, where we use the $\PP^\ell_H$-projection of the finite element initial condition $u_{0,h}$ onto the multiscale space $\tilde{V}^\ell_H$ as per equation \eqref{eq:prototypical_thetaLOD_init}.

We note that the definitions and theorems in this section are stated using the infinite-dimensional space $V_0$, but carry over to $V_h$ as well. Henceforth, we will refer to these results using the fine-scale space $V_h$ in place of $V_0$.

\section{Stability and error analysis}\label{sec:stability_error}
In this section, we analyse the error between the finite element and LOD approximations.
The main result is the following theorem.
\begin{theorem}[Error FEM --- LOD]\label{thm:LOD_error}
    Let $\bold{u_h}$ be the solution to \eqref{eq:fully_discrete_FEM_scheme} and $\bold{\tilde u^\ell_H}$ the solution to \eqref{eq:prototypical_thetaLOD}. The error is bounded by
    \begin{align}\label{main_thm_1}
        \| u_{n,h} - \tilde u^\ell_{n,H}\|_V
        \lesssim (H &+ \ell^{(d-1)/2}\exp{(-c\ell)})
        \bigg(t_n^{-1/2}\|u_{0,h}\|_V \\
        &+ \max_{1\leq j\leq n} \|f_j\|_H  + \bigg(\sum_{j=1}^n \tau \|\ddt f_j\|^2_H \bigg)^{1/2}\bigg).
    \end{align}
    If, in addition, $f_j\in V$ for $1\leq j \leq n$, and $f_1 \in V_0$, the following higher order bound holds:
    \begin{align}\label{main_thm_2}
        \| u_{n,h} - \tilde u^\ell_{n,H}\|_V
        \lesssim (H^2 &+ \ell^{(d-1)/2}\exp{(-c\ell)})
        \bigg(t_n^{-1}\|u_{0,h}\|_V \\
        &+ \max_{1\leq j\leq n} \|f_j\|_V  + \bigg(\sum_{j=1}^n \tau \|\ddt f_j\|^2_H \bigg)^{1/2}\bigg).
    \end{align}
\end{theorem}

For the error analysis, we rely on some results from the stationary case in \cite{HaMaMo25}. We let $v \in V_h$ satisfy the equation 
\begin{align}\label{g_def}
a(v,w_h) = m(g,w_h), \quad \forall w_h \in V_h,
\end{align}
where either $g\in H$ or $g\in V$ depending on the required regularity imposed by the bounds below. In this setting, we derive the following result for the projection error. Note that the bound in $L^2$-norm is sub-optimal, but allows us to derive optimal order bounds for the total error without assuming additional regularity.  

\begin{lemma}\label{lemma:P_proj_err}
Let $v\in V_h$ and $g$ satisfy \eqref{g_def}. For the projection $\PP^\ell_H$ in \eqref{P_proj_def} we have the following bounds. It holds that
\begin{align}
\|v - \PP^\ell_H v\|_V &\lesssim (H + \ell^{(d-1)/2}\exp{(-c\ell)})\|g\|_H \label{eq:P_proj_err_V} \\
\|v - \PP^\ell_H v\|_V &\lesssim H^2 \|g\|_V + \ell^{(d-1)/2}\exp{(-c\ell)} \| g\|_H \label{eq:P_proj_err_V_H2}\\
\|v - \PP^\ell_H v\|_{H} &\lesssim (H+\ell^{(d-1)/2}\exp{(-c\ell)})\|v\|_V \label{eq:P_proj_err_L2}\\
\|v - \PP^\ell_H v\|_{H} &\lesssim (H+\ell^{(d-1)/2}\exp{(-c\ell)})^2\|g\|_{H} \label{eq:P_proj_err_L2_H2} \end{align}
and for additional $w \in V_h$
\begin{align}
m(v -  \PP^\ell_H v, w) &\lesssim \|v\|_V(H^2\|w\|_V + \ell^{(d-1)/2}\exp{(-c\ell)}\|w\|_H)\label{eq:P_proj_err_neg}.
\end{align}
\end{lemma}
\begin{proof}
    The bounds \eqref{eq:P_proj_err_V} and \eqref{eq:P_proj_err_V_H2} follow directly from \cite[Theorem 6.1]{HaMaMo25}. To derive the bounds in $H$-norm, we use an Aubin--Nitsche type argument. Let $z\in V_h$ be the solution to the following auxiliary problem 
    \begin{align}\label{P_proj_aux}
        a(z, w_h) = m(v - \PP^\ell_H v,w_h), \quad \forall w_h \in V_h.
    \end{align}
    We derive
    \begin{align*}
        \|v - \PP^\ell_H v\|^2_H &= a(z,v-\PP^\ell_H v) = a(z - \PP^\ell_H z,v-\PP^\ell_H v) \\&\lesssim \|z - \PP^\ell_H z\|_V \|v-\PP^\ell_H v\|_V \\
        &\lesssim (H+\ell^{(d-1)/2}\exp{(-c\ell)})\|v - \PP^\ell_H v\|_{H} \,\|v - \PP^\ell_H v\|_V.
    \end{align*}
    Using the stability $\|v - \PP^\ell_H v\|_V \lesssim \|v\|_V$, we deduce \eqref{eq:P_proj_err_L2}. Instead using \eqref{eq:P_proj_err_V} to bound $\|v - \PP^\ell_H v\|_V \lesssim (H+\ell^{(d-1)/2}\exp{(-c\ell)})\|g\|_H$, we deduce \eqref{eq:P_proj_err_L2_H2}.

    To prove the negative norm type bound in \eqref{eq:P_proj_err_neg}, we use a more general auxiliary problem of the form
    \begin{align*}
        a(z, w_h) = m(w,w_h), \quad \forall w_h \in V_h.
    \end{align*}
    Symmetry and Galerkin orthogonality give us that
    \begin{align*}
        m(v - \PP^\ell_H v,w) &= a(z, v - \PP^\ell_H v) = a(z - \PP^\ell_H z, v - \PP^\ell_H v) \\&\leq \|z - \PP^\ell_H z\|_a\|v\|_a.
    \end{align*}
    Now using the stationary result \cite[Theorem 6.1]{HaMaMo25} with $w \in V_h \subset V$, we may conclude \eqref{eq:P_proj_err_neg}.
\end{proof}

We are now ready to analyze the error for the time dependent problem.

\begin{proof}[Proof of Theorem~\ref{thm:LOD_error}]
The bound in \eqref{main_thm_1} follows by applying the techniques for the classical parabolic problem on a single domain, see \cite[Theorem~9.3]{MaPe20} and \cite{MaPe18}. We focus here on proving the higher order bound in \eqref{main_thm_2}.
     
    The analysis in this proof is divided into two cases, one where the initial data vanishes, i.e., $u_{0,h}=0$, and one where the right hand side vanishes, i.e., $f=0$. Since the problem is linear, the result for the full problem is achieved by considering a superposition of the two cases.
    
    We begin by splitting the error into two parts:
    \begin{align*}
        u_{n,h} - \tilde u^{\ell}_{n,H} = u_{n,h} - \PP^\ell_H u_{n,h} + \PP^\ell_H u_{n,h} - \tilde u^{\ell}_{n,H} =: \rho_n + \theta_n.
    \end{align*}
    Note that $a(u_{n,h},v_h) = (f_n - \ddt u_{n,h},v_h)$ for $v_h\in V_h$, which gives us $g$ in Lemma~\ref{lemma:P_proj_err}. It follows that
    \begin{align*}
        \|\rho_n\|_V 
        &\lesssim H^2 \| f_n - \ddt u_{n,h}\|_{V} +  \ell^{(d-1)/2}\exp{(-c\ell)}\| f_n - \ddt u_{n,h}\|_{H} \\
        &\leq H^2 (\|f_n\|_V + \|\ddt u_{n,h}\|_{V}) + \ell^{(d-1)/2}\exp{(-c\ell)}(\|f_n\|_H + \|\ddt u_{n,h}\|_{H}).
    \end{align*}
    This is bounded by Lemma~\ref{lemma:FEM_regularity}. When $u_{0,h}=0$, we get
    \begin{align*}
        \|\rho_n\|^2_V 
        &\lesssim H^4 \bigg(\|f_n\|^2_V + 
        \|f_1\|^2_V + \sum_{j = 1}^n \tau \|\ddt f_j\|^2_H
        \bigg) \\
        &+ \ell^{d-1}\exp{(-2c\ell)}
        \bigg(\|f_n\|^2_H + \|f_1\|^2_H +  \sum_{j=1}^n \tau\|\ddt f_j\|^2_H\bigg)
    \end{align*}
    if $f_1 \in V_0$. When $f=0$, we get
    \begin{align*}
        \|\rho_n\|^2_V &\lesssim \bigg( \frac{H^4}{t_n^{2}} + \ell^{d-1}\exp{(-2c\ell)} \frac{1}{t_n} \bigg) \|u_{0,h}\|^2_V.
    \end{align*}
    
    To bound $\theta_n$, we note that it satisfies the following parabolic equation
    \begin{align}\label{eq:theta_eq}
        m\!\left(\ddt \theta_n,\tilde{v}^\ell_H\right)
	+ a({\theta}_{n}, \tilde{v}^\ell_H) = -(\ddt \rho_n,\tilde{v}^\ell_H)_\Omega, \quad \forall \tilde v^\ell_H \in \tilde V^\ell_H.
    \end{align}
    First, assume that $u_{0,h}=0$. The stability in Lemma \ref{lemma:stability_fem} gives us that
    \begin{align*}
       \|{\theta}_{n}\|^2_V  \lesssim \sum_{j=1}^n \tau\|\ddt \rho_j\|^2_{H},
    \end{align*}
    where we have used that $\theta_0 = 0$. For $j\ge2$ we have $a(\bar\partial_tu_{j,h},v_h)=m(\bar\partial_tf_j-\bar\partial_t^2u_{j,h},v_h)$ for $v_h\in V_h$, so \eqref{eq:P_proj_err_L2_H2} gives $$\|\bar\partial_t\rho_j\|_H^2\lesssim(H+\ell^{(d-1)/2}\exp(-c\ell))^4\|\ddt f_j-\ddt^2u_{j,h}\|_H^2 .$$
 For $j=1$ we use that $\rho_0=0$, so $\bar\partial_t\rho_1=\tau^{-1}\rho_1$, and that $$a(u_{1,h},v_h)=m(\Pi_hf_1-\bar\partial_tu_{1,h},v_h).$$ Then \eqref{eq:P_proj_err_L2_H2} and \eqref{eq:FEM_regularity_1_alt2} give
 \begin{align*}\tau\|\ddt \rho_1\|_H^2&\lesssim\tau^{-1}(H+\ell^{(d-1)/2}\exp(-c\ell))^4\|\Pi_hf_1-\ddt u_{1,h}\|_H^2\\&\lesssim(H+\ell^{(d-1)/2}\exp(-c\ell))^4\|f_1
   \|_V^2 .
   \end{align*}
   Applying \eqref{eq:FEM_regularity_1_alt} to the terms with $j\ge2$, we obtain
     \begin{align*}
       \| \theta_n \|^2_V
       \lesssim (H + \ell^{(d-1)/2} \exp{(-c\ell)})^4 \bigg(\|f_1\|^2_V +  \sum_{j=1}^n \tau\|\ddt f_j\|^2_H\bigg).
    \end{align*}
    
    Now, instead assume that $f=0$. We first consider $n=1$. Choosing $\tilde v^\ell_H=\tau\theta_1$ in \eqref{eq:theta_eq} and using $\theta_0=0$ gives
    \begin{align*}
    \|\theta_1\|_H^2+\tau\|\theta_1\|_a^2=-(\rho_1,\theta_1)+(\rho_0,\theta_1).
    \end{align*}
    By \eqref{eq:P_proj_err_L2_H2} and \eqref{eq:FEM_regularity_2_a}, $\|\rho_1\|_H\lesssim(H^2+\ell^{(d-1)/2}\exp(-c\ell))\tau^{-1/2}\|u_{0,h}\|_V$, and by \eqref{eq:P_proj_err_neg}, $$(\rho_0,\theta_1)\lesssim(H^2+\ell^{(d-1)/2}\exp(-c\ell))\|u_{0,h}\|_V\|\theta_1\|_a.$$ Young's inequality then gives
\begin{align}
	\|\theta_1\|_H^2+\tau\|\theta_1\|_a^2\lesssim\tau^{-1}(H^2+\ell^{(d-1)/2}\exp(-c\ell))^2\|u_{0,h}\|_V^2, \label{eq:theta_1_f0}
\end{align}
which proves the bound for $n=1$, where we note that $\tau^{-1} = t_1^{-1}$.

Now let $n\ge2$. We choose $\tilde v^\ell_H = \ddt \theta_n$ in \eqref{eq:theta_eq} and follow the stability argument in \cref{lemma:stability_fem}. We arrive at
    \begin{align*}
        \|\theta_n\|^2_a \leq \tau \|\ddt \rho_n\|^2_H + \|\theta_{n-1}\|^2_a.
    \end{align*}
To handle the negative powers of $t_n$ that will appear when we bound $\ddt \rho_n$, we multiply the inequality by $t_n^3$. We further subtract $t_{n-1}^3\|\theta_{n-1}\|^2_a$ and use $(t_n^3 - t_{n-1}^3)\leq 7\tau t_{n-1}^2$ to obtain
    \begin{align*}
        t_n^3\|\theta_n\|^2_a - t_{n-1}^3\|\theta_{n-1}\|^2_a
        &\lesssim \tau t^3_n\|\ddt \rho_n\|^2_H + \tau t_{n-1}^2\|\theta_{n-1}\|^2_a.
    \end{align*}
 Summing from $j=2$ to $n$ and using \cref{lemma:P_proj_err,lemma:FEM_regularity} and \eqref{eq:theta_1_f0}, this gives us
    \begin{align}
        t_n^3\|\theta_n\|^2_a
        &\lesssim t_1^3\|\theta_1\|_a^2 + (H + \ell^{(d-1)/2}\exp{(-c\ell)})^4 \sum_{j = 2}^n \tau t^3_j\|\ddt^2 u_{j,h}\|^2_H \notag
        \\&\qquad+ \sum_{j = 2}^n \tau t_{j - 1}^2 \|\theta_{j-1}\|^2_a \notag \\
        &\lesssim t_n(H^2+\ell^{(d-1)/2}\exp(-c\ell))^2\|u_{0,h}\|_{V}^2
        + \sum_{j = 2}^n \tau t_{j - 1}^2 \|\theta_{j-1}\|^2_a, \label{eq:theta_eq_0}
    \end{align}
 where we have used that $a(\ddt u_{j,h},v_h) = m(-\ddt^2 u_{j,h},v_h)$ for $v_h \in V_h$ since $f = 0$.

Next, we need to bound $\sum_{j=1}^n\tau t_{j}^2\|\theta_{j}\|^2_a$. For this purpose, we choose $\tilde v^\ell_H = \tau \theta_n$ in \eqref{eq:theta_eq} and use Cauchy-Schwarz and Young's inequality, to arrive at
\begin{align*}
	\|\theta_n\|^2_H + \tau \|\theta_n\|^2_a 
	&\leq \frac{1}{2} \big( \tau \|\ddt \rho_n\|_H + \|\theta_{n-1}\|_H\big)^2 + \frac{1}{2}\|\theta_n\|^2_H.
\end{align*}
Multiplying by $2t_n^2$, applying weighted Young's inequality as per
$$
2\tau t_n^2 \|\ddt\rho_n\|_H \|\theta_{n-1}\|_H \leq \tau t_n^3 \|\ddt\rho_n\|_H^2 + \tau t_n \|\theta_{n-1}\|_H^2
$$
and using the simple observation that $\tau \leq t_n$, we get
\begin{align*}
	t_n^2 \|\theta_n\|^2_H + 2 \tau t_n^2 \|\theta_n\|^2_a
	&\leq 2 \tau t^3_n \|\ddt \rho_n\|^2_H + (t_n^2 + \tau t_n) \|\theta_{n-1}\|^2_H.
\end{align*}
Now subtracting $t_{n-1}^2 \|\theta_{n-1}\|^2_H$ from both sides and using $t_n^2 + \tau t_n - t_{n-1}^2 = \tau (3t_{n-1} + 2\tau) \leq 5 \tau t_{n-1}$ for $n\ge2$, we obtain
\begin{align*}
	t_n^2 \|\theta_n\|^2_H - t_{n-1}^2 \|\theta_{n-1}\|^2_H + 2 \tau t_n^2 \|\theta_n\|^2_a 
	&\leq 2 \tau t^3_n \|\ddt \rho_n\|^2_H + 5 \tau t_{n-1} \|\theta_{n-1}\|^2_H.
\end{align*}
Lastly, summing from $j=2$ to $n$, ignoring the first nonnegative term, and using Lemmas~\ref{lemma:P_proj_err} and \ref{lemma:FEM_regularity} and the bound in \eqref{eq:theta_1_f0}, we obtain
\begin{align*}
	\sum_{j = 2}^n &\tau t_j^2 \|\theta_j\|^2_a
	\lesssim t_1^2\|\theta_1\|_H^2 + \sum_{j = 2}^n \tau t^3_j \|\ddt \rho_j\|^2_H + \sum_{j = 2}^n \tau t_{j-1} \|\theta_{j-1}\|^2_H \notag \\
	&\lesssim t_1^2\|\theta_1\|_H^2 + (H + \ell^{(d - 1)/2} \exp{(-c\ell)})^4 \sum_{j = 2}^n \tau t^3_j \|\ddt^2 u_{j,h}\|^2_H \notag \\&\qquad+ \sum_{j=2}^n \tau  t_{j-1} \|\theta_{j - 1}\|^2_H \notag \\
	&\lesssim t_n (H^2+\ell^{(d-1)/2}\exp(-c\ell))^2 \|u_{0,h}\|^2_V + \sum_{j=2}^n \tau  t_{j-1} \|\theta_{j - 1}\|^2_H.
\end{align*}
Due to \eqref{eq:theta_1_f0} the missing term (for $j=1$) on the left hand side is bounded by
\begin{align*}
\tau t_1^2\|\theta_1\|_a^2 \lesssim t_n(H^2+\ell^{(d-1)/2}\exp(-c\ell))^2\|u_{0,h}\|_V^2 
\end{align*}
and we conclude
\begin{align}
	\sum_{j = 1}^n \tau t_j^2 \|\theta_j\|^2_a
	&\lesssim t_n (H^2+\ell^{(d-1)/2}\exp(-c\ell))^2 \|u_{0,h}\|^2_V \notag \\ &\qquad+ \sum_{j=2}^n \tau  t_{j-1} \|\theta_{j - 1}\|^2_H.
	\label{eq:theta_eq2}
\end{align}

In order to bound $\sum_{j=1}^n \tau  t_{j} \|\theta_{j}\|^2_H$, we start by multiplying by $\tau$ and summing over $j=1$ to $n$ in \eqref{eq:theta_eq}. We get
\begin{align*}
	m\!\left(\theta_n,\tilde{v}^\ell_H\right)
	+ a(\sum_{j=1}^n \tau {\theta}_{j}, \tilde{v}^\ell_H) 
	&= -(\rho_n,\tilde{v}^\ell_H)_\Omega + (\rho_0,\tilde{v}^\ell_H)_\Omega,
	\quad \text{for all } \tilde v^\ell_H \in \tilde V^\ell_H,
\end{align*}
where we have used that $\theta_0=0$. Choosing $\tilde v^\ell_H = \theta_n$, letting $\bar \theta_n \coloneqq \sum_{j=1}^n \tau \theta_j$, we can rewrite this as
\begin{align*}
	\|\theta_n\|^2_H
	+ a(\bar \theta_n, \theta_n)
	&= -(\rho_n,\theta_n)_{\Omega} + (\rho_0,\theta_n)_{\Omega}.
\end{align*}
Multiplying by $\tau$ again and noticing that $\bar \theta_n - \bar \theta_{n-1} = \tau \theta_n$, this turns into
\begin{align*}
	\tau \|\theta_n\|^2_H
	+ a(\bar \theta_n, \bar \theta_n - \bar \theta_{n-1})
	= -\tau (\rho_n, \theta_n)_{\Omega} +(\rho_0, \bar\theta_n - \bar\theta_{n-1})_{\Omega}.
\end{align*}
Now using that $2 a(\bar \theta_n, \bar \theta_n - \bar \theta_{n-1}) = \|\bar \theta_n\|_a^2 - \|\bar \theta_{n-1}\|_a^2 + \|\bar \theta_n - \bar \theta_{n-1}\|_a^2$ and summing over $n$, this gives us 
\begin{align*}
	\sum_{j = 1}^n \tau \|\theta_j\|^2_H
	&+ \frac{1}{2} \|\bar \theta_n\|_a^2
	\leq \sum_{j = 1}^n \tau |(\rho_j, \theta_j)_{\Omega}| + |(\rho_0,\bar\theta_n)_{\Omega}|\\
	&\leq \sum_{j = 1}^n \tau \|\rho_j\|_H \|\theta_j\|_H + C \big(H^2 + \ell^{(d-1)/2} e^{-c\ell} \big) \|\bar\theta_n\|_a \|u_{0,h}\|_V,
\end{align*}
where we have also applied Cauchy--Schwarz along with \cref{eq:P_proj_err_neg} and used that $\|\cdot\|^2_H \leq \|\cdot\|^2_V \leq C \|\cdot\|^2_a$.
Now multiplying by $2$, applying Young's inequality to both terms on the right hand side, and using Lemmas~\ref{lemma:P_proj_err} and \ref{lemma:stability_fem}, we obtain
\begin{align*}
	\sum_{j = 1}^n
	&\tau \|\theta_j\|^2_H
	\lesssim \sum_{j = 1}^n \tau \|\rho_j\|^2_H 
	+ \big(H^2 + \ell^{(d-1)/2} e^{-c\ell} \big)^2 \|u_{0,h}\|^2_V\\
	&\lesssim \sum_{j = 1}^n \tau (H + \ell^{(d - 1)/2} \exp{(-c\ell)})^4 \|\ddt u_{j,h}\|^2_H
	+ (H^2 + \ell^{\frac{d-1}{2}} e^{-c\ell})^2 \|u_{0,h}\|^2_V\\
	&\lesssim (H^2 + \ell^{\frac{d-1}{2}} e^{-c\ell})^2 \|u_{0,h}\|^2_V.
\end{align*}
Thus, we conclude
\begin{align*}
\sum_{j = 1}^n \tau t_j \|\theta_j\|^2_H 
&\lesssim t_n \sum_{j = 1}^n \tau \|\theta_j\|^2_H
\lesssim t_n (H^2 + \ell^{\frac{d-1}{2}} e^{-c\ell})^2 \|u_{0,h}\|^2_V.
\end{align*}
Combining this with \eqref{eq:theta_eq2} and \eqref{eq:theta_eq_0} gives us
\begin{align*}
	t_n^3\|\theta_n\|^2_a \lesssim t_n (H^2+ \ell^{(d-1)/2}\exp{(-c\ell)})^2 \|u_{0,h}\|^2_V
\end{align*}
and we arrive at
\begin{align*}
	\|\theta_n\|_a \lesssim t_n^{-1} (H^2+ \ell^{(d-1)/2}\exp{(-c\ell)}) \|u_{0,h}\|_V.
\end{align*}
Using the coercivity of $a(\cdot,\cdot)$ and considering a superposition of the cases with either vanishing initial data or vanishing right hand side respectively, we finally deduce
\begin{align*}
	\|u_{n,h} - \tilde u^\ell_{n,H}\|_V
	\lesssim (H^2 &+ \ell^{(d-1)/2}\exp{(-c\ell)})\bigg( t_n^{-1} \|u_{0,h}\|_V
	\\& + \|f_1\|_{V} + \|f_n\|_V + \bigg(\sum_{j=1}^n \tau \|\ddt f_j\|^2_H \bigg)^{1/2}\bigg),
\end{align*}
which concludes the proof.
\end{proof}

\section{Numerical experiments}\label{sec:numerics}

In this section, we perform numerical experiments to verify that we do indeed obtain the convergence predicted in \cref{thm:LOD_error}. The domain that is being used throughout this section is shown in \cref{subfig:ex4}, where the blue thick lines correspond to interfaces, and the red thin lines correspond to a coarse mesh using $H = 1/16$. The experiments measure the error $\| u_{N,h} - \tilde u^{\ell}_{N,H} \|_a$, where the reference solution $u_{N,h}$ is the finite element solution at time $T = 1$ using a fine grid $\Tau_h$ with the fine mesh size $h = 1/64$, and $\tilde u^{\ell}_{N,H}$ is the LOD solution at time $T = 1$ using a coarse mesh $\Tau_H$ and $\ell$ number of layers for computing the basis functions. Note that the error with respect to the true solution $u(t_N)$ additionally is affected by the error $\|u(t_N) - u_{N,h}\|_a$. The time step being used in the numerical experiments is $\tau = 0.01$. Given initial data $u^{c}_0$, the numerical initial data is chosen as $u^{c}_{0,h} \coloneqq \RR_h u^{c}_0$ for the reference solution and $\tilde u_{0,H}^{c,\ell} \coloneqq \PP^\ell_H u^{c}_{0,h}$ for the multiscale solution.

\subsection*{Experiment 1}

In the first experiment, we consider coefficients that are varying on a scale that is not resolved by the coarse mesh. We let $A^0$ be piecewise constant on the fine mesh $\Tau_h$ with uniformly random values in the interval $[0.01, 1]$ and $A^1 = \sin(30\pi x)\sin(30\pi y) + 1.1$. Furthermore, we let the source term be $f^c = 0$ and the initial data $u^c_0 = xy(1-x)(1-y)$, for $c \in \{0,1\}$, and let $B^1 = 1$, which represents a moderate coupling between the bulk and interface subdomain segments. The solution at time step $t = 0.1$ is shown in \cref{subfig:ex1_sol_t=0.1}. We note that the multiscale effects on the interfaces are quite visible in this experiment.

In \cref{subfig:conv_wrt_ell_ms}, we confirm exponential convergence of the localization error with respect to $\ell$ until the methodological error takes over and we reach a plateau. Similarly, in \cref{subfig:conv_wrt_H_ms}, we see the expected $H^2$-convergence of the prototypical method error until the localization error becomes dominant. Both these convergence rates are in accordance with \cref{thm:LOD_error}.

\begin{figure}
\begin{subfigure}{.49\textwidth}
%
%
\definecolor{mycolor1}{rgb}{0.06600,0.44300,0.74500}%
\definecolor{mycolor2}{rgb}{0.86600,0.32900,0.00000}%
\definecolor{mycolor3}{rgb}{0.92900,0.69400,0.12500}%
\definecolor{mycolor4}{rgb}{0.52100,0.08600,0.81900}%
\definecolor{mycolor5}{rgb}{0.12941,0.12941,0.12941}%
\begin{tikzpicture}[scale=.32]

\begin{axis}[%
width=5.918in,
height=6.792in,
at={(1.624in,0.917in)},
scale only axis,
xmin=1,
xmax=5,
xtick={1,2,3,4,5},
xlabel style={font=\color{mycolor5}\Huge, yshift=-20pt},
xlabel={$\ell$},
ymode=log,
ymin=0.0005,
ymax=0.13,
yminorticks=true,
ticklabel style={font=\Huge},
ylabel style={font=\color{mycolor5}\Huge, yshift=50pt},
ylabel={$\frac{\|u_{N,h} - \tilde{u}^{\ell}_{N,H}\|_a}{\|u_{N,h}\|_a}$},
axis background/.style={fill=white},
title style={font=\bfseries\color{mycolor5}\Huge},
title={Convergence w.r.t. $\ell$},
legend style={at={(0.03,0.03)}, anchor=south west, legend cell align=left, align=left, font=\Huge}
]
\addplot [color=mycolor1, line width=2.0pt, mark size=2.0pt, mark=o, mark options={solid, mycolor1}]
  table[row sep=crcr]{%
1	0.0757861183654461\\
2	0.020867098988583\\
3	0.0139327998222848\\
4	0.0131831237685023\\
5	0.0133184715786539\\
};
\addlegendentry{$H = 2^{-1}$}

\addplot [color=mycolor2, line width=2.0pt, mark size=4.0pt, mark=o, mark options={solid, mycolor2}]
  table[row sep=crcr]{%
1	0.109767284017835\\
2	0.0274135698917154\\
3	0.00965283136553584\\
4	0.00464805595295778\\
5	0.00423705603578199\\
};
\addlegendentry{$H = 2^{-2}$}

\addplot [color=mycolor3, line width=2.0pt, mark size=6.0pt, mark=o, mark options={solid, mycolor3}]
  table[row sep=crcr]{%
1	0.124555737534631\\
2	0.0367710354456435\\
3	0.0103435297630332\\
4	0.00346472021600768\\
5	0.00168639690454486\\
};
\addlegendentry{$H = 2^{-3}$}

\addplot [color=mycolor4, line width=2.0pt, mark size=8.0pt, mark=o, mark options={solid, mycolor4}]
  table[row sep=crcr]{%
1	0.102211991910136\\
2	0.0327316835564017\\
3	0.00741036042380798\\
4	0.00264253592862206\\
5	0.000867436000903442\\
};
\addlegendentry{$H = 2^{-4}$}

\addplot [color=black, dashed]
  table[row sep=crcr]{%
1	0.0602388423824404\\
2	0.0181435906578825\\
3	0.00546474448945852\\
4	0.00164594940980401\\
5	0.000495750435333272\\
};
\addlegendentry{$e^{-1.2\ell}$}

\end{axis}
\end{tikzpicture}%
	\caption{}\label{subfig:conv_wrt_ell_ms}
\end{subfigure}
\begin{subfigure}{.49\textwidth}
%
%
\definecolor{mycolor1}{rgb}{0.06600,0.44300,0.74500}%
\definecolor{mycolor2}{rgb}{0.86600,0.32900,0.00000}%
\definecolor{mycolor3}{rgb}{0.92900,0.69400,0.12500}%
\definecolor{mycolor4}{rgb}{0.52100,0.08600,0.81900}%
\definecolor{mycolor5}{rgb}{0.12941,0.12941,0.12941}%
\begin{tikzpicture}[scale=.32]

\begin{axis}[%
width=6.458in,
height=6.792in,
at={(1.083in,0.917in)},
scale only axis,
xmode=log,
xmin=0.0625,
xmax=1,
xtick={0.0625,0.125,0.25,0.5,1},
xticklabels={{1/16},{1/8},{1/4},{1/2},{1}},
xminorticks=true,
xlabel style={font=\color{mycolor5}\Huge, yshift=-20pt},
xlabel={$H$},
ymode=log,
ymin=0.0005,
ymax=0.1,
yminorticks=true,
ticklabel style={font=\Huge},
ylabel style={font=\color{mycolor5}\Huge, yshift=50pt},
ylabel={$\frac{\|u_{N,h} - \tilde{u}^{\ell}_{N,H}\|_a}{\|u_{N,h}\|_a}$},
axis background/.style={fill=white},
title style={font=\bfseries\color{mycolor5}\Huge},
title={Convergence w.r.t. $H$},
legend style={at={(0.97,0.03)}, anchor=south east, legend cell align=left, align=left, font=\Huge}
]
\addplot [color=mycolor1, line width=2.0pt, mark size=2.0pt, mark=o, mark options={solid, mycolor1}]
  table[row sep=crcr]{%
1	0.0769305387363978\\
0.5	0.020867098988583\\
0.25	0.0274135698917154\\
0.125	0.0367710354456435\\
0.0625	0.0327316835564017\\
};
\addlegendentry{$\ell = 2$}

\addplot [color=mycolor2, line width=2.0pt, mark size=4.0pt, mark=o, mark options={solid, mycolor2}]
  table[row sep=crcr]{%
1	0.0773108155286707\\
0.5	0.0139327998222848\\
0.25	0.00965283136553584\\
0.125	0.0103435297630332\\
0.0625	0.00741036042380798\\
};
\addlegendentry{$\ell = 3$}

\addplot [color=mycolor3, line width=2.0pt, mark size=6.0pt, mark=o, mark options={solid, mycolor3}]
  table[row sep=crcr]{%
1	0.077310941007937\\
0.5	0.0131831237685023\\
0.25	0.00464805595295778\\
0.125	0.00346472021600768\\
0.0625	0.00264253592862206\\
};
\addlegendentry{$\ell = 4$}

\addplot [color=mycolor4, line width=2.0pt, mark size=8.0pt, mark=o, mark options={solid, mycolor4}]
  table[row sep=crcr]{%
1	0.0773109410079371\\
0.5	0.0133184715786539\\
0.25	0.00423705603578199\\
0.125	0.00168639690454486\\
0.0625	0.000867436000903442\\
};
\addlegendentry{$\ell = 5$}

\addplot [color=black, dashed]
  table[row sep=crcr]{%
1	0.04\\
0.5	0.01\\
0.25	0.0025\\
0.125	0.000625\\
0.0625	0.00015625\\
};
\addlegendentry{$H^2$}

\end{axis}
\end{tikzpicture}%
	\caption{}\label{subfig:conv_wrt_H_ms}
\end{subfigure}
\caption{Convergence of a multiscale problem with a vanishing source term. In \subref{subfig:conv_wrt_ell_ms}, we keep $H$ fixed and show the convergence with respect to $\ell$, whereas in \subref{subfig:conv_wrt_H_ms}, we keep $\ell$ fixed and show the convergence with respect to $H$.}\label{fig:conv_ms_case}
\end{figure}

\subsection*{Experiment 2}

\begin{figure}
\begin{subfigure}{.32\textwidth}
	\includegraphics[scale=.18]{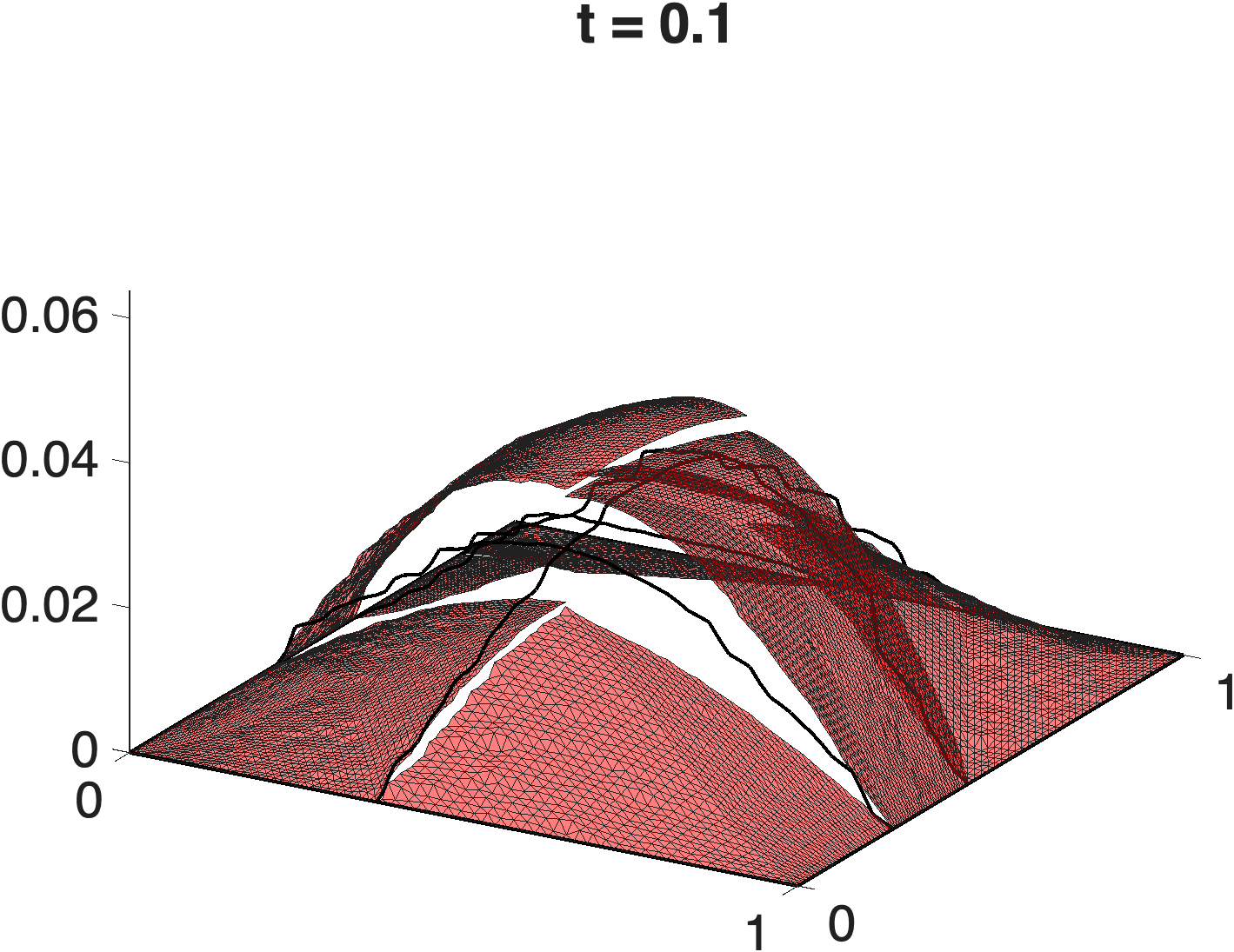}
	\caption{}\label{subfig:ex1_sol_t=0.1}
\end{subfigure}
\begin{subfigure}{.32\textwidth}
	\includegraphics[scale=.18]{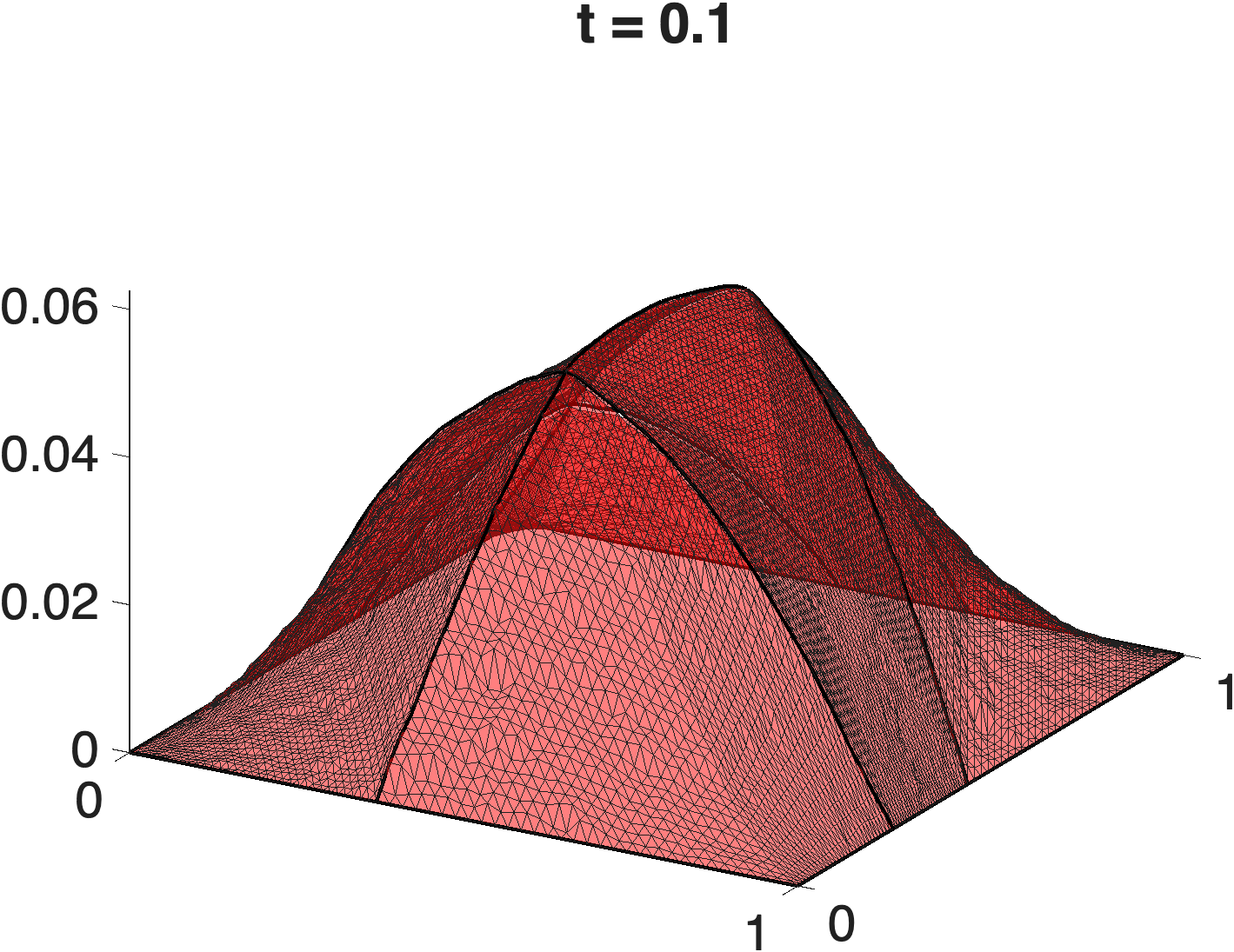}
	\caption{}\label{subfig:ex2_sol_t=0.1}
\end{subfigure}
\caption{In \subref{subfig:ex1_sol_t=0.1}, the solution at time $t = 0.1$ is depicted for experiment 1, and \subref{subfig:ex2_sol_t=0.1} shows the corresponding solution for experiment 2, using a stronger connection between bulk and interface parts.}\label{fig:sol}
\end{figure}

In the second experiment, the coefficients and data are as in Experiment 1, except for $A^1$ and $B^1$, which are set to $A^1 = 0.01$ and $B^1 = 100$, the latter representing a stronger coupling between the bulk and interface subdomains. In \cref{subfig:ex2_sol_t=0.1}, we can clearly see that this coupling is much stronger than in the previous experiment.

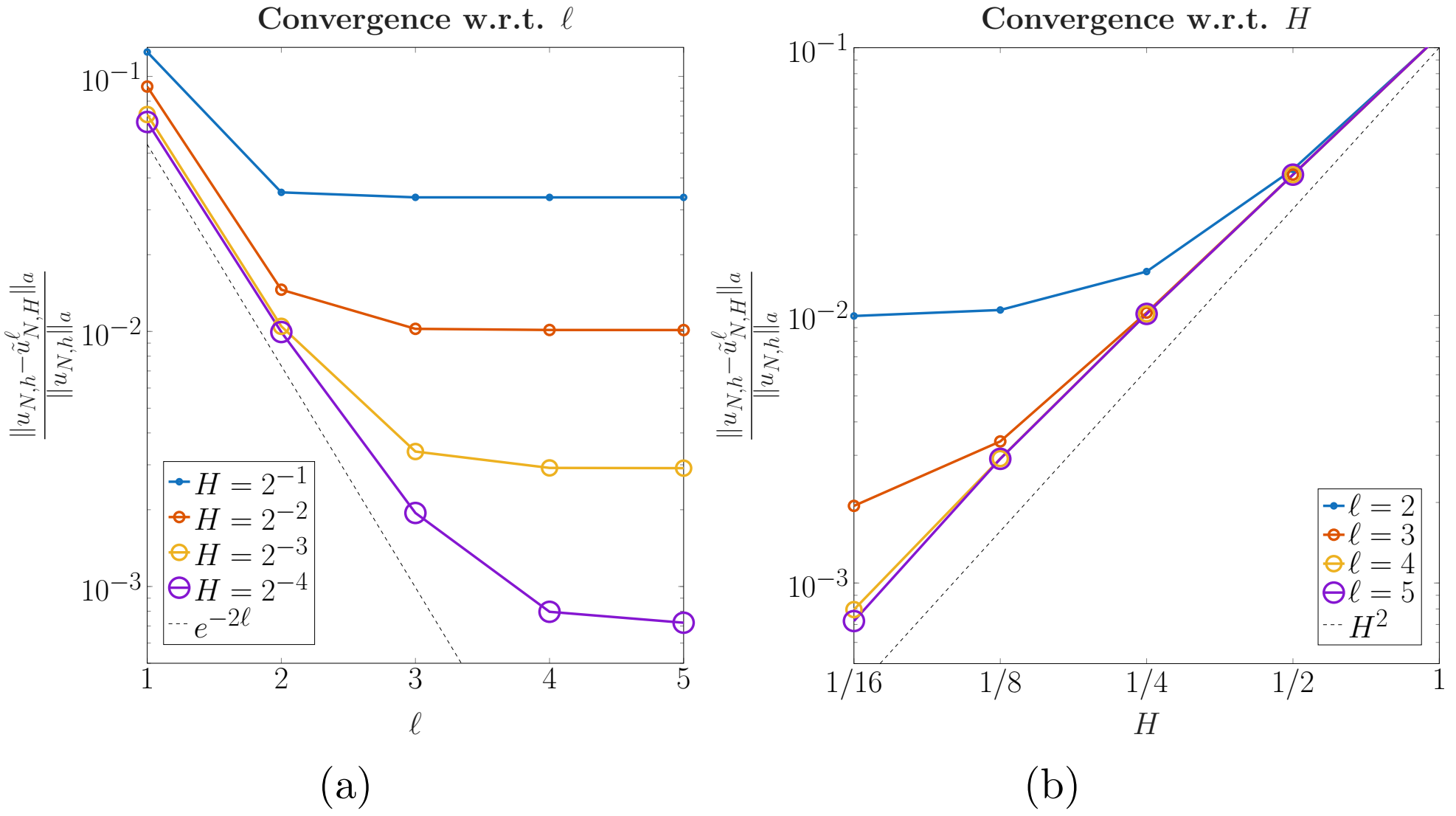
\begin{figure}
\begin{subfigure}{.49\textwidth}
%
%
\definecolor{mycolor1}{rgb}{0.06600,0.44300,0.74500}%
\definecolor{mycolor2}{rgb}{0.86600,0.32900,0.00000}%
\definecolor{mycolor3}{rgb}{0.92900,0.69400,0.12500}%
\definecolor{mycolor4}{rgb}{0.52100,0.08600,0.81900}%
\definecolor{mycolor5}{rgb}{0.12941,0.12941,0.12941}%
\begin{tikzpicture}[scale=.32]

\begin{axis}[%
width=5.918in,
height=6.792in,
at={(1.624in,0.917in)},
scale only axis,
xmin=1,
xmax=5,
xtick={1,2,3,4,5},
xlabel style={font=\color{mycolor5}\Huge, yshift=-20pt},
xlabel={$\ell$},
ymode=log,
ymin=0.0005,
ymax=0.13,
yminorticks=true,
ticklabel style={font=\Huge},
ylabel style={font=\color{mycolor5}\Huge, yshift=50pt},
ylabel={$\frac{\|u_{N,h} - \tilde{u}^{\ell}_{N,H}\|_a}{\|u_{N,h}\|_a}$},
axis background/.style={fill=white},
title style={font=\bfseries\color{mycolor5}\Huge},
title={Convergence w.r.t. $\ell$},
legend style={at={(0.03,0.03)}, anchor=south west, legend cell align=left, align=left, font=\Huge}
]
\addplot [color=mycolor1, line width=2.0pt, mark size=2.0pt, mark=o, mark options={solid, mycolor1}]
  table[row sep=crcr]{%
1	0.124667237166514\\
2	0.0351098710584169\\
3	0.0335595729728193\\
4	0.0335511176963997\\
5	0.0335533557068245\\
};
\addlegendentry{$H = 2^{-1}$}

\addplot [color=mycolor2, line width=2.0pt, mark size=4.0pt, mark=o, mark options={solid, mycolor2}]
  table[row sep=crcr]{%
1	0.0912477491575232\\
2	0.0145787516881205\\
3	0.0102383496352107\\
4	0.0101346675602496\\
5	0.0101273875539595\\
};
\addlegendentry{$H = 2^{-2}$}

\addplot [color=mycolor3, line width=2.0pt, mark size=6.0pt, mark=o, mark options={solid, mycolor3}]
  table[row sep=crcr]{%
1	0.0708916957690284\\
2	0.0104733164121392\\
3	0.00338181420922511\\
4	0.00291736285341556\\
5	0.00291065432458943\\
};
\addlegendentry{$H = 2^{-3}$}

\addplot [color=mycolor4, line width=2.0pt, mark size=8.0pt, mark=o, mark options={solid, mycolor4}]
  table[row sep=crcr]{%
1	0.0662981170709823\\
2	0.0099468539193724\\
3	0.00194233883877475\\
4	0.000795817201593638\\
5	0.000721063068029307\\
};
\addlegendentry{$H = 2^{-4}$}

\addplot [color=black, dashed]
  table[row sep=crcr]{%
1	0.0541341132946451\\
2	0.00732625555549367\\
3	0.000991500870666543\\
4	0.000134185051161005\\
5	1.81599719049939e-05\\
};
\addlegendentry{$e^{-2\ell}$}

\end{axis}
\end{tikzpicture}%
	\caption{}\label{subfig:conv_wrt_ell_B1_100}
\end{subfigure}
\begin{subfigure}{.49\textwidth}
%
%
\definecolor{mycolor1}{rgb}{0.06600,0.44300,0.74500}%
\definecolor{mycolor2}{rgb}{0.86600,0.32900,0.00000}%
\definecolor{mycolor3}{rgb}{0.92900,0.69400,0.12500}%
\definecolor{mycolor4}{rgb}{0.52100,0.08600,0.81900}%
\definecolor{mycolor5}{rgb}{0.12941,0.12941,0.12941}%
\begin{tikzpicture}[scale=.32]

\begin{axis}[%
width=6.458in,
height=6.792in,
at={(1.083in,0.917in)},
scale only axis,
xmode=log,
xmin=0.0625,
xmax=1,
xtick={0.0625,0.125,0.25,0.5,1},
xticklabels={{1/16},{1/8},{1/4},{1/2},{1}},
xminorticks=true,
xlabel style={font=\color{mycolor5}\Huge, yshift=-20pt},
xlabel={$H$},
ymode=log,
ymin=0.0005,
ymax=0.1,
yminorticks=true,
ticklabel style={font=\Huge},
ylabel style={font=\color{mycolor5}\Huge, yshift=50pt},
ylabel={$\frac{\|u_{N,h} - \tilde{u}^{\ell}_{N,H}\|_a}{\|u_{N,h}\|_a}$},
axis background/.style={fill=white},
title style={font=\bfseries\color{mycolor5}\Huge},
title={Convergence w.r.t. $H$},
legend style={at={(0.97,0.03)}, anchor=south east, legend cell align=left, align=left, font=\Huge}
]
\addplot [color=mycolor1, line width=2.0pt, mark size=2.0pt, mark=o, mark options={solid, mycolor1}]
  table[row sep=crcr]{%
1	0.110337296217681\\
0.5	0.0351098710584169\\
0.25	0.0145787516881205\\
0.125	0.0104733164121392\\
0.0625	0.0099468539193724\\
};
\addlegendentry{$\ell = 2$}

\addplot [color=mycolor2, line width=2.0pt, mark size=4.0pt, mark=o, mark options={solid, mycolor2}]
  table[row sep=crcr]{%
1	0.110945586779059\\
0.5	0.0335595729728193\\
0.25	0.0102383496352107\\
0.125	0.00338181420922511\\
0.0625	0.00194233883877475\\
};
\addlegendentry{$\ell = 3$}

\addplot [color=mycolor3, line width=2.0pt, mark size=6.0pt, mark=o, mark options={solid, mycolor3}]
  table[row sep=crcr]{%
1	0.110949945779128\\
0.5	0.0335511176963997\\
0.25	0.0101346675602496\\
0.125	0.00291736285341556\\
0.0625	0.000795817201593638\\
};
\addlegendentry{$\ell = 4$}

\addplot [color=mycolor4, line width=2.0pt, mark size=8.0pt, mark=o, mark options={solid, mycolor4}]
  table[row sep=crcr]{%
1	0.110949945779128\\
0.5	0.0335533557068245\\
0.25	0.0101273875539595\\
0.125	0.00291065432458943\\
0.0625	0.000721063068029307\\
};
\addlegendentry{$\ell = 5$}

\addplot [color=black, dashed]
  table[row sep=crcr]{%
1	0.1\\
0.5	0.025\\
0.25	0.00625\\
0.125	0.0015625\\
0.0625	0.000390625\\
};
\addlegendentry{$H^2$}

\end{axis}
\end{tikzpicture}%
	\caption{}\label{subfig:conv_wrt_H_B1_100}
\end{subfigure}
\caption{Convergence of a multiscale problem with a strong coupling between the bulk and the interfaces, $B^1 = 100$. In \subref{subfig:conv_wrt_ell_B1_100}, we keep $H$ fixed and vary $\ell$, whereas in \subref{subfig:conv_wrt_H_B1_100}, we keep $\ell$ fixed and vary $H$.}\label{fig:conv_B1=100_case}
\end{figure}

In \cref{fig:conv_B1=100_case}, the convergence that is obtained from this case is shown. Note that we can see the dependence on the problem coefficients of the convergence rate with respect to $\ell$, as we reach a convergence rate near $e^{-2\ell}$ instead of the previously seen $e^{-1.2\ell}$.

\subsection*{Experiment 3}

In the third numerical experiment, we examine the case where $u^c_0 = 0$ and we add a source term $f^c = t \sin(\pi x)\sin(\pi y)$ for $c \in \{0,1\}$. We let $A^0$ be as in the previous experiments, $A^1 = 1$ and $B^1 = 1$. In other words, we have a moderate coupling between the bulk and interface parts, rapidly varying diffusion in the bulk subdomains, a constant moderate diffusion on the interfaces and a source term that is increasing linearly in time.
In \cref{fig:ex3_conv}, we see the obtained convergence for the third experiment. Again, we see the expected convergence behavior, with the convergence with respect to $\ell$ again having a lower rate than for the strongly coupled case in Experiment 2.

\begin{figure}
\begin{subfigure}{.49\textwidth}
%
%
\definecolor{mycolor1}{rgb}{0.06600,0.44300,0.74500}%
\definecolor{mycolor2}{rgb}{0.86600,0.32900,0.00000}%
\definecolor{mycolor3}{rgb}{0.92900,0.69400,0.12500}%
\definecolor{mycolor4}{rgb}{0.52100,0.08600,0.81900}%
\definecolor{mycolor5}{rgb}{0.12941,0.12941,0.12941}%
\begin{tikzpicture}[scale=.32]

\begin{axis}[%
width=5.918in,
height=6.792in,
at={(1.624in,0.917in)},
scale only axis,
xmin=1,
xmax=5,
xtick={1,2,3,4,5},
xlabel style={font=\color{mycolor5}\Huge, yshift=-20pt},
xlabel={$\ell$},
ymode=log,
ymin=0.0005,
ymax=0.1,
yminorticks=true,
ticklabel style={font=\Huge},
ylabel style={font=\color{mycolor5}\Huge, yshift=50pt},
ylabel={$\frac{\|u_{N,h} - \tilde{u}^{\ell}_{N,H}\|_a}{\|u_{N,h}\|_a}$},
axis background/.style={fill=white},
title style={font=\bfseries\color{mycolor5}\Huge},
title={Convergence w.r.t. $\ell$},
legend style={at={(0.03,0.03)}, anchor=south west, legend cell align=left, align=left, font=\Huge}
]
\addplot [color=mycolor1, line width=2.0pt, mark size=2.0pt, mark=o, mark options={solid, mycolor1}]
  table[row sep=crcr]{%
1	0.0748565885329408\\
2	0.022511789424059\\
3	0.018018591088077\\
4	0.0173163844819075\\
5	0.0173989455793568\\
};
\addlegendentry{$H = 2^{-1}$}

\addplot [color=mycolor2, line width=2.0pt, mark size=4.0pt, mark=o, mark options={solid, mycolor2}]
  table[row sep=crcr]{%
1	0.0752258065583343\\
2	0.0235286818188108\\
3	0.00755422397506282\\
4	0.00436311989795421\\
5	0.00416731465779799\\
};
\addlegendentry{$H = 2^{-2}$}

\addplot [color=mycolor3, line width=2.0pt, mark size=6.0pt, mark=o, mark options={solid, mycolor3}]
  table[row sep=crcr]{%
1	0.0566205539975842\\
2	0.0198897544567366\\
3	0.00682955524996308\\
4	0.00224003183439839\\
5	0.00117478863698466\\
};
\addlegendentry{$H = 2^{-3}$}

\addplot [color=mycolor4, line width=2.0pt, mark size=8.0pt, mark=o, mark options={solid, mycolor4}]
  table[row sep=crcr]{%
1	0.0437847592734771\\
2	0.014908181826117\\
3	0.00523400844516708\\
4	0.00175525263589575\\
5	0.000610878863983063\\
};
\addlegendentry{$H = 2^{-4}$}

\addplot [color=black, dashed]
  table[row sep=crcr]{%
1	0.0294303552937154\\
2	0.010826822658929\\
3	0.00398296546942912\\
4	0.00146525111109873\\
5	0.000539035759926837\\
};
\addlegendentry{$e^{-\ell}$}

\end{axis}
\end{tikzpicture}%
	\caption{}\label{subfig:ex3_conv_ell}
\end{subfigure}
\begin{subfigure}{.49\textwidth}
%
%
\definecolor{mycolor1}{rgb}{0.06600,0.44300,0.74500}%
\definecolor{mycolor2}{rgb}{0.86600,0.32900,0.00000}%
\definecolor{mycolor3}{rgb}{0.92900,0.69400,0.12500}%
\definecolor{mycolor4}{rgb}{0.52100,0.08600,0.81900}%
\definecolor{mycolor5}{rgb}{0.12941,0.12941,0.12941}%
\begin{tikzpicture}[scale=.32]

\begin{axis}[%
width=6.458in,
height=6.792in,
at={(1.083in,0.917in)},
scale only axis,
xmode=log,
xmin=0.0625,
xmax=1,
xtick={0.0625,0.125,0.25,0.5,1},
xticklabels={{1/16},{1/8},{1/4},{1/2},{1}},
xminorticks=true,
xlabel style={font=\color{mycolor5}\Huge, yshift=-20pt},
xlabel={$H$},
ymode=log,
ymin=0.0005,
ymax=0.1,
yminorticks=true,
ticklabel style={font=\Huge},
ylabel style={font=\color{mycolor5}\Huge, yshift=50pt},
ylabel={$\frac{\|u_{N,h} - \tilde{u}^{\ell}_{N,H}\|_a}{\|u_{N,h}\|_a}$},
axis background/.style={fill=white},
title style={font=\bfseries\color{mycolor5}\Huge},
title={Convergence w.r.t. $H$},
legend style={at={(0.97,0.03)}, anchor=south east, legend cell align=left, align=left, font=\Huge}
]
\addplot [color=mycolor1, line width=2.0pt, mark size=2.0pt, mark=o, mark options={solid, mycolor1}]
  table[row sep=crcr]{%
1	0.0780899508684682\\
0.5	0.022511789424059\\
0.25	0.0235286818188108\\
0.125	0.0198897544567366\\
0.0625	0.014908181826117\\
};
\addlegendentry{$\ell = 2$}

\addplot [color=mycolor2, line width=2.0pt, mark size=4.0pt, mark=o, mark options={solid, mycolor2}]
  table[row sep=crcr]{%
1	0.0782816911175243\\
0.5	0.018018591088077\\
0.25	0.00755422397506282\\
0.125	0.00682955524996308\\
0.0625	0.00523400844516708\\
};
\addlegendentry{$\ell = 3$}

\addplot [color=mycolor3, line width=2.0pt, mark size=6.0pt, mark=o, mark options={solid, mycolor3}]
  table[row sep=crcr]{%
1	0.0782817474986204\\
0.5	0.0173163844819075\\
0.25	0.00436311989795421\\
0.125	0.00224003183439839\\
0.0625	0.00175525263589575\\
};
\addlegendentry{$\ell = 4$}

\addplot [color=mycolor4, line width=2.0pt, mark size=8.0pt, mark=o, mark options={solid, mycolor4}]
  table[row sep=crcr]{%
1	0.0782817474986204\\
0.5	0.0173989455793568\\
0.25	0.00416731465779799\\
0.125	0.00117478863698466\\
0.0625	0.000610878863983063\\
};
\addlegendentry{$\ell = 5$}

\addplot [color=black, dashed]
  table[row sep=crcr]{%
1	0.04\\
0.5	0.01\\
0.25	0.0025\\
0.125	0.000625\\
0.0625	0.00015625\\
};
\addlegendentry{$H^2$}

\end{axis}
\end{tikzpicture}%
	\caption{}\label{subfig:ex3_conv_H}
\end{subfigure}
\caption{Convergence of a multiscale problem with a zero initial state and increasing source term. In \subref{subfig:ex3_conv_ell}, we keep $H$ fixed and show the convergence with respect to $\ell$, whereas in \subref{subfig:ex3_conv_H}, we keep $\ell$ fixed and show the convergence with respect to $H$.}\label{fig:ex3_conv}
\end{figure}

\subsection*{Experiment 4}

\begin{figure}
\begin{subfigure}{.49\textwidth}
	\includegraphics[scale=.46]{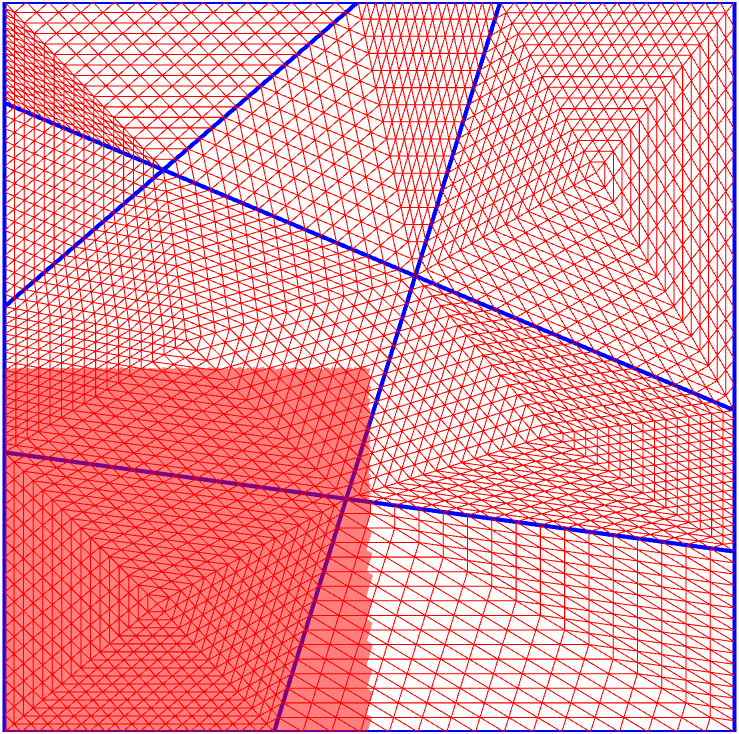}\vspace{.5cm}
	\caption{}\label{subfig:ex4}
\end{subfigure}
\begin{subfigure}{.49\textwidth}
%
%
\definecolor{mycolor1}{rgb}{0.06600,0.44300,0.74500}%
\definecolor{mycolor2}{rgb}{0.86600,0.32900,0.00000}%
\definecolor{mycolor3}{rgb}{0.92900,0.69400,0.12500}%
\definecolor{mycolor4}{rgb}{0.52100,0.08600,0.81900}%
\definecolor{mycolor5}{rgb}{0.12941,0.12941,0.12941}%
\begin{tikzpicture}[scale=.32]

\begin{axis}[%
width=6.458in,
height=6.792in,
at={(1.083in,0.917in)},
scale only axis,
xmode=log,
xmin=0.0625,
xmax=1,
xtick={0.0625,0.125,0.25,0.5,1},
xticklabels={{1/16},{1/8},{1/4},{1/2},{1}},
xminorticks=true,
xlabel style={font=\color{mycolor5}\Huge, yshift=-20pt},
xlabel={$H$},
ymode=log,
ymin=0.001,
ymax=0.206,
yminorticks=true,
ticklabel style={font=\Huge},
ylabel style={font=\color{mycolor5}\Huge, yshift=50pt},
ylabel={$\frac{\|u_{N,h} - \tilde{u}^{\ell}_{N,H}\|_a}{\|u_{N,h}\|_a}$},
axis background/.style={fill=white},
title style={font=\bfseries\color{mycolor5}\Huge},
title={Convergence w.r.t. $H$},
legend style={at={(0.97,0.03)}, anchor=south east, legend cell align=left, align=left, font=\Huge}
]
\addplot [color=mycolor1, line width=2.0pt, mark size=2.0pt, mark=o, mark options={solid, mycolor1}]
  table[row sep=crcr]{%
1	0.205708319977051\\
0.5	0.0790346146986811\\
0.25	0.0348748630300137\\
0.125	0.0251083841991174\\
0.0625	0.0153991759701262\\
};
\addlegendentry{$\ell = 2$}

\addplot [color=mycolor2, line width=2.0pt, mark size=4.0pt, mark=o, mark options={solid, mycolor2}]
  table[row sep=crcr]{%
1	0.205924341801302\\
0.5	0.0705949795809623\\
0.25	0.0293532586263146\\
0.125	0.014510395768756\\
0.0625	0.00605875499586753\\
};
\addlegendentry{$\ell = 3$}

\addplot [color=mycolor3, line width=2.0pt, mark size=6.0pt, mark=o, mark options={solid, mycolor3}]
  table[row sep=crcr]{%
1	0.205924400547852\\
0.5	0.0700857816039944\\
0.25	0.0270418556331738\\
0.125	0.0126932203845499\\
0.0625	0.00273500701429741\\
};
\addlegendentry{$\ell = 4$}

\addplot [color=mycolor4, line width=2.0pt, mark size=8.0pt, mark=o, mark options={solid, mycolor4}]
  table[row sep=crcr]{%
1	0.205924400547852\\
0.5	0.0700366076457099\\
0.25	0.0269938753785034\\
0.125	0.0123715095829276\\
0.0625	0.00212028712013693\\
};
\addlegendentry{$\ell = 5$}

\addplot [color=black, dashed]
  table[row sep=crcr]{%
1	0.205\\
0.5	0.1025\\
0.25	0.05125\\
0.125	0.025625\\
0.0625	0.0128125\\
};
\addlegendentry{$H$}

\addplot [color=black, dashed]
  table[row sep=crcr]{%
1	0.205\\
0.5	0.05125\\
0.25	0.0128125\\
0.125	0.003203125\\
0.0625	0.00080078125\\
};
\addlegendentry{$H^2$}

\end{axis}
\end{tikzpicture}%
	\caption{}\label{subfig:ex4_conv_H}
\end{subfigure}
\caption{Convergence of a problem using a source term that is not in $H^1$. In \subref{subfig:ex4}, the supporting area, marked in red, of the functions  $f^c$, $c \in \{0,1\}$, is shown. Outside of this area, these functions are set to $0$. In \subref{subfig:ex4_conv_H}, we show the convergence with respect to $H$ and see that it does not reach the $H^2$-rate.}\label{fig:ex4}
\end{figure}
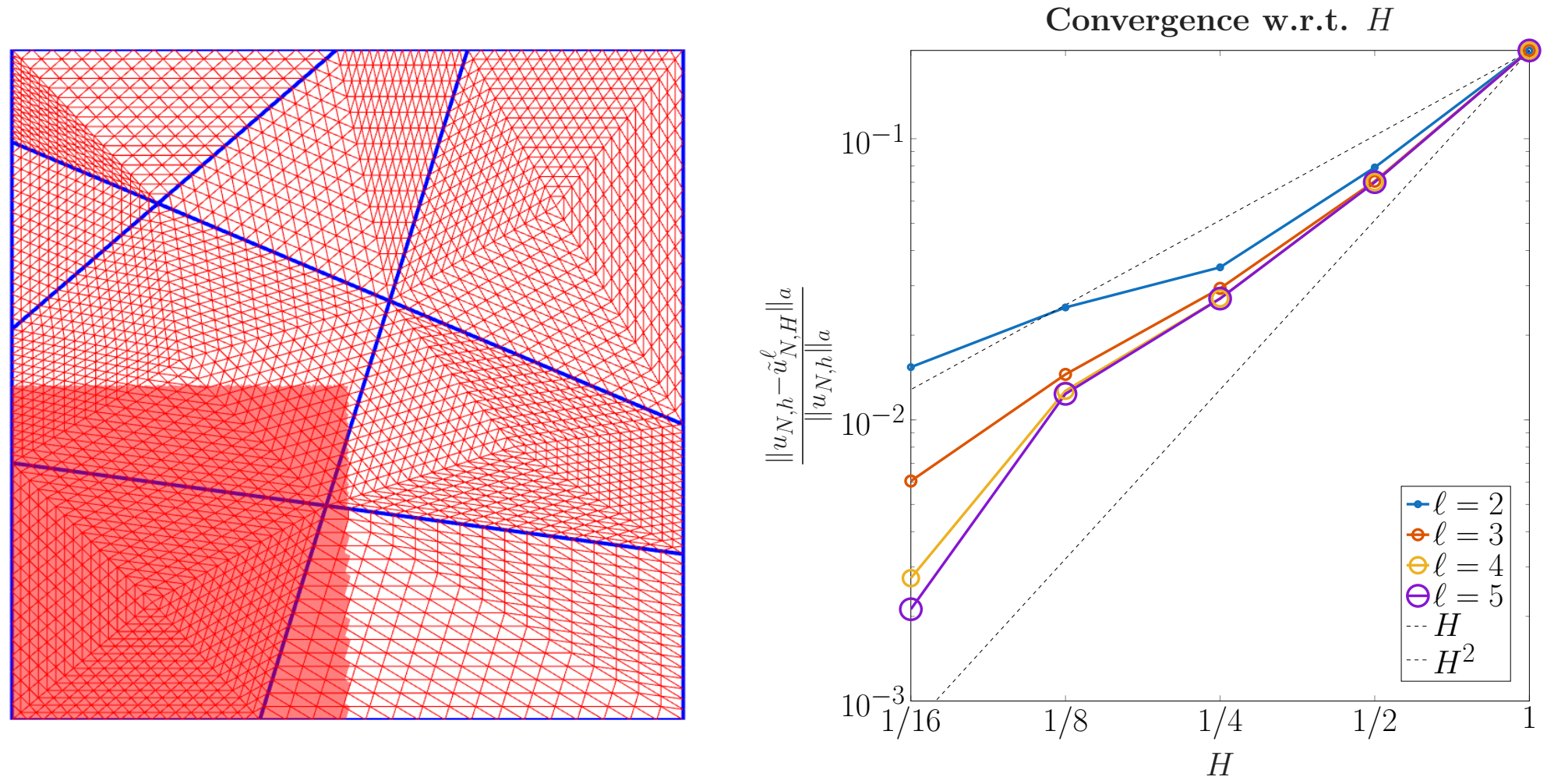

Lastly, we examine the case where the right hand side does not have $H^1$-regularity, that is, $f^c \notin V$ for $c \in \{0,1\}$. 
In \cref{subfig:ex4}, the domain is plotted with its coarse mesh at the finest level that is used in the experiments, $H = 1/16$. 
We let $f^c = xy$ on the supporting area, indicated in red, and $f^c = 0$ on the rest of the domain, i.e., our source term has a sudden jump. The boundary to the supporting area follows the fine mesh but cuts through the coarse mesh.

The rest of the coefficients and the initial data are as in Experiment 3. In \cref{subfig:ex4_conv_H}, we see that the convergence with respect to $H$ does not reach the level $H^2$, but stays somewhere in between $H$ and $H^2$.

\section*{Acknowledgments}

The work of the first author was supported by Swedish Research Council, project no. 2023-03258 VR. We also acknowledge funding from Stiftelsen Wilhelm och Martina Lundgrens Vetenskapsfond, project no. 2026-GU-5532, which has enabled research visits for closer collaboration during this project. Finally, we would like to thank Lucia Swoboda for fruitful discussions.

\printbibliography

\appendix

\section{Continuous embedding}\label[appendix]{app:cont_embedding}
In this section, we state and prove the result used in the proof of theorem \cref{thm:existence_uniqueness} in order to use the Lions--Magenes Lemma.
\begin{lemma}
The spaces $V_0$, $H$ and $V^{-1}$ as defined in \cref{subsection:function_spaces} constitute a Gelfand triple, i.e.,
\begin{equation}
V_0 \hookrightarrow H \hookrightarrow V^{-1},
\end{equation}
where the first embedding is compact.
\end{lemma}

\begin{proof}
To show that $V_0 \hookrightarrow H$, we need that $V_0 \subset H$ and that $\|f\|_H \lesssim \|f\|_V$ for $f \in V_0$.
It is easy to see from the definitions of $V_0$ and $H$ that $V_0 \subset H$. Furthermore, $\|f\|_H \leq C \|f\|_V$ clearly holds and density is obtained through a standard argument:
\begin{equation*}
	H = \overline{ \prod_{i \in I^0} \mathcal D(\Omega^0_i) \times  \prod_{j \in I^1} \mathcal D(\Omega^1_j) } \subseteq \overline V \subseteq H,
\end{equation*}
where $\mathcal D$ denotes the space of smooth compactly supported functions and the closure is taken in respect to the $L^2$-norm. Compactness follows from the Rellich--Kondrachov theorem on each $\Omega^c_i$, $i \in I^c$ for $c \in \{0,1\}$.

To prove that $H \hookrightarrow V^{-1}$, we define for $f \in H$ the functional $F_f$ on $V_0$ by 
\begin{equation*}
	F_f(v) \coloneqq \int_{\Omega^0} f^0 v^0 \d x + \int_{\Omega^1} f^1 v^1 \d x, \quad v \in V_0.
\end{equation*}
We then have that $|F_f(v)| \lesssim \left( \|f^0\|_{L^2(\Omega^0)} + \|f^1\|_{L^2(\Omega^1)} \right) \|v\|_V$,
showing that $F_f$ is a continuous linear functional on $V_0$, i.e., $F_f \in V^{-1}$.
We note that
\begin{align*}
	\|f\|_{V^{-1}} &\coloneqq \sup_{\substack{v \in V_0\\v \neq 0}} \frac{|F_f(v)|}{\|v\|_V} \lesssim \|f^0\|_{L^2(\Omega^0)} + \|f^1\|_{L^2(\Omega^1)} \lesssim \|f\|_H,
\end{align*}
which shows that $\|f\|_{V^{-1}} \lesssim \|f\|_H$ and thus concludes the proof.
\end{proof}

\end{document}